\documentclass[11pt]{article}

\usepackage{amsmath,amsthm,amssymb,amsfonts}
\usepackage{mathtools,array,booktabs,float}
\usepackage{enumitem,needspace,graphicx,xcolor,tikz}
\usetikzlibrary{calc,decorations.pathreplacing}

\usepackage[hidelinks,hyperfootnotes=false]{hyperref}
\usepackage[nameinlink,noabbrev]{cleveref}
\allowdisplaybreaks
\numberwithin{equation}{section}
\newtheorem{theorem}{Theorem}[section]
\newtheorem{corollary}[theorem]{Corollary}
\newtheorem{lemma}[theorem]{Lemma}

\newtheorem{conjecture}[theorem]{Conjecture}

\newenvironment{Proof}[1][Proof]
  {\par\pushQED{\qed}\noindent\textbf{#1.}\ }
  {\popQED\par\medskip}

\newcommand{\Z}{\mathbb Z}
\newcommand{\claw}{K_{1,3}}
\newcommand{\JCTB}{\emph{J. Combin. Theory Ser. B}}

\newcommand{\DM}{\emph{Discrete Math.}}

\setlist[enumerate]{label=\textup{(\arabic*)},ref=\arabic*,itemsep=2pt,topsep=4pt,leftmargin=2.3em}
\crefname{theorem}{theorem}{theorems}
\Crefname{theorem}{Theorem}{Theorems}
\crefname{lemma}{lemma}{lemmas}
\Crefname{lemma}{Lemma}{Lemmas}
\crefname{corollary}{corollary}{corollaries}
\Crefname{corollary}{Corollary}{Corollaries}

\tikzset{
  obs/base/.style={font=\small,text=black,line cap=round,line join=round},
  obs/vertex/.style={circle,fill=black,draw=black,line width=.65pt,
    inner sep=0pt,minimum size=4.8pt},
  obs/edge/.style={draw=black,line width=.95pt},
  obs/title/.style={font=\small,align=center},
  obs/note/.style={font=\footnotesize,align=center},
  obs/label/.style={font=\footnotesize,inner sep=2pt}
}

\title{\vspace{-2.05em}Forbidden pairs for nowhere-zero $3$-flows\\ in $2$-edge-connected graphs}
\author{Jiaao Li and Hongli Liao\\[5pt]
  \small School of Mathematical Sciences and LPMC, Nankai University, Tianjin 300071, China\\
  \small \href{mailto:lijiaao@nankai.edu.cn}{\texttt{lijiaao@nankai.edu.cn}}\qquad
  \href{mailto:hongli.liao@mail.nankai.edu.cn}{\texttt{hongli.liao@mail.nankai.edu.cn}}}
\date{}
\hypersetup{pdftitle={Forbidden pairs for nowhere-zero 3-flows in 2-edge-connected graphs},
  pdfauthor={Jiaao Li and Hongli Liao}}

\begin{document}
\maketitle
\vspace{-1.8em}

\begin{abstract}



Tutte's $3$-flow conjecture asserts that every $4$-edge-connected graph admits a nowhere-zero $3$-flow. Since a flow-admissible graph is bridgeless, the natural setting for the existence problem of 3-flow is the class of $2$-edge-connected graphs, and a fruitful approach is to impose forbidden induced subgraph conditions.

We investigate forbidden induced subgraph conditions for the existence of nowhere-zero $3$-flows in $2$-edge-connected graphs. A graph is $\{S,T\}$-free if it contains neither $S$ nor $T$ as an induced subgraph.
We characterize all pairs $\{S,T\}$ for which every $2$-edge-connected $\{S,T\}$-free graph of sufficiently large order admits a nowhere-zero $3$-flow, without assuming that $S$ or $T$ is connected. 


\end{abstract}

\section{Introduction}
Our forbidden subgraph results concern finite simple graphs. In flow arguments we also allow loopless multigraphs and count parallel edges with multiplicity when taking degrees.  We follow Bondy and Murty~\cite{Bondy2008} for undefined terminology.

For an integer $k\ge2$, a \emph{nowhere-zero $k$-flow} of a multigraph $G$ is a pair
$(D,f)$, where $D$ is an orientation of $G$ and $f:E(G)\to\{\pm1,\ldots,\pm(k-1)\}$
satisfies the flow conservation law at each vertex. Tutte~\cite{Tutte1954,Tutte1966}
introduced integer flows as a dual notion to map coloring and proposed the following
conjecture (see \cite[Unsolved Problem~48]{BondyMurty1976}).

\begin{conjecture}[Tutte]\label{conj:tutte}
Every $4$-edge-connected multigraph admits a nowhere-zero $3$-flow.
\end{conjecture}

A graph is \emph{$H$-free} if it contains no induced copy of $H$.
Chen, Lai and Lai~\cite{CLL2001}  reduced Conjecture~\ref{conj:tutte} to
line graphs. Since no line graph contains an induced claw $\claw$, the
conjecture is equivalent to its restriction to $\claw$-free graphs.

Indeed, replace each vertex $v$ of a $4$-edge-connected multigraph $G$ by a
clique of order at least $\max\{5,d_G(v)\}$, attaching the edges at $v$ to
distinct vertices. Each vertex has at most one neighbor outside its clique,
so the new graph is simple and $\claw$-free. A cut splitting a clique has size at
least four, and any other cut comes from $G$. Summing the flow equations over
each clique shows that a nowhere-zero $3$-flow restricts to one on $G$.

Thus Conjecture~\ref{conj:tutte} holds if and only if, for every graph $H$,
every sufficiently large $4$-edge-connected $H$-free graph admits a nowhere-zero
$3$-flow. For the converse take $H=\claw$, since the cliques may be arbitrarily large.

The same construction gives arbitrarily large $3$-edge-connected $\claw$-free 
graphs without a nowhere-zero $3$-flow. Replace just one vertex of $K_4$ 
by a large clique (see Han, Lai and Li~\cite{HLL2018}). The resulting
graph consists of a triangle and a clique joined by three independent edges.
It is $\claw$-free and remains connected after the deletion of any two edges.
Contracting the clique gives $K_4$, which admits no nowhere-zero $3$-flow
by Lemma~\ref{fnd:degree-three}.

Which induced subgraphs can we forbid to guarantee a nowhere-zero $3$-flow at lower edge-connectivity?
Since a graph with a bridge admits no nowhere-zero flow, we consider this
question for $2$-edge-connected graphs, that is, connected graphs without
bridges. Let $G\cup H$ denote the disjoint union of $G$ and $H$, and $rH$
the disjoint union of $r$ copies of $H$.

\begin{theorem}\label{thm:single}
Let $H$ be a graph of order at least three. Every $2$-edge-connected $H$-free graph of
sufficiently large order admits a nowhere-zero $3$-flow if and only if $H\cong P_3$ or
$H\cong K_1\cup K_2$.
\end{theorem}


We now consider two forbidden graphs, neither of which suffices alone.
A graph is \emph{$\mathcal H$-free}
if it is $H$-free for every $H\in\mathcal H$. For two families, $\mathcal H_1\preceq\mathcal H_2$
means that each member of $\mathcal H_2$ contains a member of $\mathcal H_1$ as an induced
subgraph. Thus every $\mathcal H_1$-free graph is $\mathcal H_2$-free whenever
$\mathcal H_1\preceq\mathcal H_2$. Let $L_b$ be obtained from $K_b$ by adding a
pendant edge, where $b\ge3$. In particular, $L_3=Z_1$ is the \emph{paw}.
Our main result is the following.

\begin{theorem}\label{thm:main}
Let $S$ and $T$ be distinct graphs of order at least three with $S,T\notin\{P_3,K_1\cup
K_2\}$. Then every $2$-edge-connected $\{S,T\}$-free graph of sufficiently large order
admits a nowhere-zero $3$-flow if and only if at least one of the following holds.

\begin{enumerate}[label=\textup{(\arabic*)},ref=\thetheorem\textup{(\arabic*)}]
\item\label[theorem]{thm:case1} $\{S,T\}\preceq\{K_{1,3},K_2\cup K_3\}$.
\item\label[theorem]{thm:case2} $\{S,T\}\preceq\{P_4,Z_1\}$.
\item\label[theorem]{thm:case3} $\{S,T\}\preceq\{Z_1,K_{1,3}\cup K_1\}$.
\item\label[theorem]{thm:case4} $\{S,T\}\preceq\{K_{2,t},2K_2\}$ for some integer $t\ge2$.
\item\label[theorem]{thm:case5} $\{S,T\}\preceq\{3K_1,K_3\cup K_a\}$ for some integer $a\ge3$.
\item\label[theorem]{thm:case6} $\{S,T\}\preceq\{rK_1,K_2\cup K_a\}$ for some integers
    $r\ge4$ and $a\ge2$.
\item\label[theorem]{thm:case7} $\{S,T\}\preceq\{rK_1,L_b\}$ for some integers $r\ge3$ and
    $b\ge3$.
\end{enumerate}
\end{theorem}

The restriction on the orders of the forbidden graphs entails no loss.
No nonempty graph is $K_1$-free, and a graph is $K_2$-free if and only if
it is edgeless.
Since a connected edgeless graph has only one vertex, neither case
admits sufficiently large connected graphs.
Moreover, a graph is $2K_1$-free if and only if it is complete,
and every complete graph of order at least five is $\Z_3$-connected
by \Cref{fnd:small-cores}(7), and hence admits a nowhere-zero $3$-flow.
Thus, if either forbidden graph has one or two vertices,
the desired property holds trivially.

\Needspace{5\baselineskip}
The order bound in Theorem~\ref{thm:main} may depend on $S$ and $T$. The seven conditions are not
mutually exclusive. For instance, $\{\claw,K_3\}$ satisfies both (1) and (3).
If $S$ and $T$ are connected, then only (1)--(3) can occur. Up to symmetry,
the four possibilities are $S\in\{\claw,P_4\}$ and $T\in\{K_3,Z_1\}$.

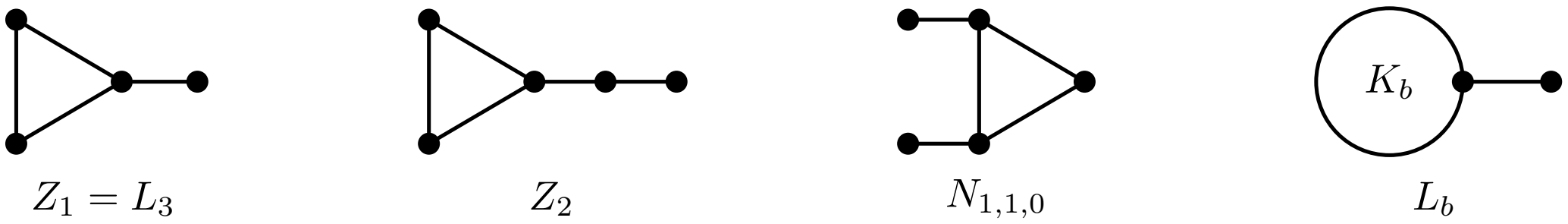
\begin{figure}[htbp]
\centering
\begin{tikzpicture}[obs/base]
\foreach \a/\s in {0/paw,3.6/path,8.4/bull}{
  \begin{scope}[xshift=\a cm,name prefix=\s-]
    \node[obs/vertex] (a) at (-.61,.54) {};
    \node[obs/vertex] (b) at (-.61,-.54) {};
    \node[obs/vertex] (c) at (.31,0) {};
    \draw[obs/edge] (a)--(b)--(c)--(a);
  \end{scope}
}

\draw[obs/edge] (paw-c)--(.97,0) node[obs/vertex]{};
\draw[obs/edge] (path-c)--(4.53,0) node[obs/vertex]{}--(5.15,0) node[obs/vertex]{};
\draw[obs/edge] (bull-a)--(7.17,.54) node[obs/vertex]{};
\draw[obs/edge] (bull-b)--(7.17,-.54) node[obs/vertex]{};
\draw[obs/edge] (11.37,0) circle (.64);
\node at (11.37,0) {$K_b$};
\draw[obs/edge] (12.01,0) node[obs/vertex]{}--(12.78,0) node[obs/vertex]{};
\node at (.15,-1.02) {$Z_1=L_3$};
\node at (4.06,-1.02) {$Z_2$};
\node at (7.94,-1.02) {$N_{1,1,0}$};
\node at (11.76,-1.02) {$L_b$};
\end{tikzpicture}
\caption{Some special graphs which are needed.}\label{fig:regular}
\end{figure}

For $\claw$-free graphs, it is natural to ask whether we can subdivide the
pendant edge of $Z_1$ once. For $i\ge1$, let $Z_i$ be obtained by identifying one end of a path of length $i$
with a vertex of a triangle. The \emph{bull}, denoted by $N_{1,1,0}$, is obtained
from a triangle by adding one pendant edge at each of two distinct vertices.
See Figure~\ref{fig:regular}.

Fuller, Gould and Wolf~\cite{FullerGouldWolf2000} studied the structure of
connected $\{\claw,Z_2\}$-free graphs. Ma and Li~\cite{MaLi2014} characterized
the $2$-connected $\{\claw,N_{1,1,0}\}$-free graphs admitting a nowhere-zero
$3$-flow. Li and Liu~\cite{LiLiu2016} characterized the $\Z_3$-connected
graphs among the $2$-connected $\{\claw,Z_i\}$-free graphs for $i=1,2$.
For $i=2$, the only exceptions to $\Z_3$-connectivity are cycles and twenty
specified graphs. Since every cycle admits a nowhere-zero $2$-flow, every
sufficiently large $2$-connected $\{\claw,Z_2\}$-free graph admits a
nowhere-zero $3$-flow.

Allowing a cut vertex changes the answer. Identify a vertex of $K_4$ with
a vertex of $K_n$, where $n\ge4$. The resulting graph $G_{11}$ in
Figure~\ref{fig:counterexample-families} is $2$-edge-connected and contains
neither an induced $\claw$ nor an induced $P_4$. In particular, it is $Z_2$-free.
Contracting the $K_n$ gives $K_4$, so $G_{11}$ admits no nowhere-zero $3$-flow.
On the other hand, forbidding $Z_1$ in place of $Z_2$ suffices by
Theorem~\ref{thm:main}(3), since $\{\claw,Z_1\}\preceq\{Z_1,\claw\cup K_1\}$.

The same example has independence number two. Thus forbidding $3K_1$ alone
does not suffice. By Theorem~\ref{thm:main}(5), forbidding both $3K_1$ and
$2K_3$ suffices, whereas $G_7$ in Figure~\ref{fig:counterexample-families}
shows that $3K_1$ cannot be replaced by $4K_1$. For results on flows in graphs
of small independence number, see \cite{HLL2018,LiLuoWang2018,LMX2013}.


For more forbidden induced subgraph conditions that force a graph to admit  nowhere-zero 3-flow, refer to \cite{Lai2000,LiMa2016}. 
And  forbidden induced subgraph conditions  gurantee a graph to have other properties, such as hamiltionicity, 
Faudree and Gould~\cite{FaudreeGould1997} characterized the pairs of connected
graphs forcing hamiltonicity in sufficiently large $2$-connected graphs.
Li and Vr\'ana~\cite{LiVrana2017} allowed disconnected forbidden graphs.
Li, Ning and Peng~\cite{LiNingPeng2018} obtained sharp spectral conditions for hamiltonicity in $2$-connected $\claw$-free graphs.
For $2$-factors and spanning eulerian subgraphs, see
\cite{FaudreeFaudreeRyjacek2008,FujisawaSaito2012,Holub2022,LiLiuWang2024,RyjacekSaburov2010}.

\Needspace{5\baselineskip}
We outline the proof of Theorem~\ref{thm:main}. In (1), (5) and (6), we
extend a large clique, when one exists, to a maximal $\Z_3$-connected
subgraph $H$. Each vertex outside $H$ has at most one neighbor in $H$.
Thus an edge outside $H$ in (1) or (6), together with suitable vertices
of the clique, would induce a forbidden subgraph. In (5) a triangle plays
the same role. In (7) the exclusion of $L_b$ forces every vertex outside
a large clique to have many neighbors in it.

For (2) and (3), Olariu's theorem~\cite{Olariu1988} reduces the problem to
complete multipartite graphs and triangle-free graphs. In (4), when $G$
contains no $K_5^-$ as a subgraph, we find two vertices of degree two with
the same neighbors. The key observation is that for any independent set $I$,
two nonadjacent vertices outside $I$ have comparable neighborhoods in $I$,
since $G$ is $2K_2$-free. Suppressing the two vertices of degree two gives
a pair of parallel edges. We then contract a maximal $\Z_3$-connected
subgraph containing these edges and find a flow in the resulting graph.

Conversely, suppose that $\{S,T\}$ has the required property. Each sufficiently
large $2$-edge-connected graph without a nowhere-zero $3$-flow must contain an
induced $S$ or $T$. Subdivisions of $K_4$ of large girth force one of $S$ and
$T$ to be a forest. The remaining examples in Figure~\ref{fig:counterexample-families}
restrict the possible components of $S$ and $T$.

After some preliminaries in Section~\ref{fnd:section}, we prove sufficiency in
Section~\ref{sec:sufficient} and complete both proofs in Section~\ref{sec:obstructions}.

\section{Preliminaries}\label{fnd:section}
Let $K_n$, $P_n$ and $C_n$ denote the complete graph, the path and the cycle
of order $n$, respectively. Let $K_n^-=K_n-e$ for an edge $e$ of $K_n$,
and let $K_{s,t}$ be the complete bipartite graph with parts of orders $s,t$.
Let $\alpha(G)$ and $\chi(G)$ denote the independence number and the chromatic
number of $G$, respectively.

For a multigraph $G$ and $X\subseteq V(G)$, let $G[X]$ be the subgraph induced
by $X$ and $G-X=G[V(G)\setminus X]$. For disjoint sets $X,Y\subseteq V(G)$,
let $E(X,Y)$ denote the set of edges joining $X$ and $Y$ and let
$e(X,Y)=|E(X,Y)|$. For $v\notin Y$, let $e(v,Y)=e(\{v\},Y)$. We count parallel
edges with multiplicity in $d_G(v)$ and $e(X,Y)$, but each neighbor occurs
only once in $N_G(v)$. We omit the subscript when there is no ambiguity.
Let $N_X(v)=N(v)\cap X$, $d_X(v)=|N_X(v)|$ and $N[X]=X\cup\bigcup_{x\in X}N(x)$.

For a connected subgraph $H$ of $G$, let $G/H$ denote the multigraph obtained
by identifying the vertices of $H$ and deleting the resulting loops.
To \emph{suppress} a vertex of degree two with distinct neighbors $u,w$,
we delete the vertex and add an edge $uw$. Both operations retain parallel
edges.

\subsection{Modulo \texorpdfstring{$3$}{3}-orientations and integer flows}

Let $D$ be an orientation of a multigraph $G$. For each $v\in V(G)$, let
$E_D^+(v)$ and $E_D^-(v)$ denote the sets of edges directed out of and into $v$,
respectively. Let $d_D^+(v)=|E_D^+(v)|$ and $d_D^-(v)=|E_D^-(v)|$. An orientation
$D$ of $G$ is a \emph{modulo~$3$-orientation} if
\[
 d_D^+(v)-d_D^-(v)\equiv 0\pmod 3 \qquad\text{for every }v\in V(G).
\]

For an additive abelian group $A$ and a mapping $f:E(G)\to A$, define
\[
 \partial f(v)=\sum_{e\in E_D^+(v)}f(e)-\sum_{e\in E_D^-(v)}f(e).
\]
The pair $(D,f)$ is an \emph{$A$-flow} of $G$ if $\partial f(v)=0$ for every
$v\in V(G)$. It is \emph{nowhere-zero} if $f(e)\ne0$ for every $e\in E(G)$.
A nowhere-zero $k$-flow is a $\Z_3$-flow with $0<|f(e)|<k$ for every $e\in E(G)$.
For a bridgeless multigraph $G$, the least such $k$ is its \emph{flow number}.

The equivalence of (i) and (ii) below is due to Tutte~\cite{Tutte1949,Tutte1966}. For the
orientation formulation, see Jaeger~\cite{Jaeger1988} and
Li, Luo and Wang~\cite{LiLuoWang2018}.

\begin{lemma}\label{fnd:lift-integer}
For a multigraph $G$, the following statements are equivalent.
\begin{enumerate}[label=\textup{(\roman*)}]
\item $G$ has a nowhere-zero integer $3$-flow.
\item $G$ has a nowhere-zero $\Z_3$-flow.
\item $G$ has a modulo~$3$-orientation.
\end{enumerate}
\end{lemma}

To see the equivalence of (ii) and (iii), reverse each edge of value $-1$ in a
nowhere-zero $\Z_3$-flow and change its value to $1$. The resulting orientation is
a modulo~$3$-orientation. Conversely, assigning value $1$ to each edge of a
modulo~$3$-orientation gives a nowhere-zero $\Z_3$-flow.

The following observation will be used repeatedly in \Cref{sec:obstructions}.

\begin{lemma}\label{fnd:degree-three}
In a modulo~$3$-orientation of a multigraph $G$, every vertex of degree three is
a source or a sink. Consequently, if the vertices of degree three induce a subgraph
containing an odd cycle, then $G$ admits no nowhere-zero $3$-flow.
\end{lemma}

\begin{Proof}
Let $D$ be a modulo~$3$-orientation of $G$. For each vertex $v$ of degree three,
$d_D^+(v)-d_D^-(v)$ is one of $-3,-1,1,3$. Only $-3$ and $3$ are divisible by $3$, and $v$ is
a source or a sink. Two adjacent vertices of degree three cannot both be sources or both be
sinks. Thus sources and sinks alternate on any cycle of vertices of degree three. This is impossible on an odd cycle. 
The
result now follows from \Cref{fnd:lift-integer}.
\end{Proof}

\subsection{Group connectivity and contraction}

Jaeger, Linial, Payan and Tarsi~\cite{JLPT1992} introduced group connectivity.
Let $D$ be an orientation of a graph $G$ and let $A$ be an abelian group.
A mapping $b:V(G)\to A$ is a \emph{zero-sum function} if $\sum_{v\in V(G)}b(v)=0$.
The graph $G$ is \emph{$A$-connected} if for every zero-sum function $b$ there is
a mapping $f:E(G)\to A\setminus\{0\}$ with $\partial f=b$. This definition is
independent of $D$, since reversing an edge and changing the sign of its value leaves
the boundary unchanged. Taking $b=0$ and applying Lemma~\ref{fnd:lift-integer}, we
see that every $\Z_3$-connected graph admits a nowhere-zero $3$-flow.

Recall that we keep parallel edges when forming $G/H$. An edge of
$G$ with both ends in $H$ becomes a loop.
Since loops have boundary zero, deleting them does not affect a flow
on $G/H$. When we extend the flow to $G$, we first give these original
edges nonzero values and then use the $\Z_3$-connectivity of $H$ to obtain
the required boundary on $H$.

The following theorem summarizes some basic properties from
\cite{Tutte1947,Tutte1954,JLPT1992,Lai1999,Lai2000,CLL2001} 
and their immediate consequences.

\begin{theorem}\label{fnd:operations}\label{fnd:small-cores}
Let $G$ be a graph. Each of the following holds.
\begin{enumerate}[label=\textup{(\arabic*)}]
    \item\emph{(\cite{JLPT1992})}  If $G-e$ is $\Z_3$-connected for some $e\in E(G)$,
    then $G$ is $\Z_3$-connected.

    \item\emph{(\cite{JLPT1992})} If $G-v$ is $\Z_3$-connected for some $v\in V(G)$
    with $e(v,G-v)\geq 2$, then $G$ is $\Z_3$-connected.

    \item\emph{(\cite{Lai2000})} A cycle $C_n$ is $\Z_3$-connected if and only if $n=2$.

    \item\emph{(\cite{Lai1999,CLL2001})} If $H\subseteq G$, and if both $H$ and $G/H$ are
    $\Z_3$-connected, then $G$ is $\Z_3$-connected.
    Moreover, if $H$ is $\Z_3$-connected and $G/H$ admits a
    nowhere-zero $3$-flow, then $G$ admits a
    nowhere-zero $3$-flow.

    \item\emph{(\cite{Tutte1947,Tutte1954})} Suppressing a vertex of degree $2$ with distinct
    neighbors, or subdividing an edge, preserves the existence
    of a nowhere-zero $3$-flow. Suppression is allowed to create
    parallel edges.

    \item\emph{(\cite{JLPT1992})} If $G$ is obtained from two vertex-disjoint
    $\Z_3$-connected graphs $G_1$ and $G_2$ by adding at least
    two edges between them, then $G$ is $\Z_3$-connected.

    \item\emph{(\cite{JLPT1992,Lai2000})} Both $K_5^-$ and $K_q$ for every $q\geq 5$
    are $\Z_3$-connected.
\end{enumerate}
\end{theorem}


We will often choose a $\Z_3$-connected subgraph whose vertex set
is maximal under inclusion. By \Cref{fnd:operations}(2),
every vertex outside that set has at most one neighbor in it.
We will use this fact to determine the possible edges between
the subgraph and the remaining vertices.
The complete graphs of order at least $5$, which are
$\Z_3$-connected by \Cref{fnd:operations}(7), will often be
the first subgraphs that we choose.

\subsection{Joins and related graph classes}\label{sec:join_bipa}

For a graph $G$, let $\overline G$ denote its complement. The \emph{join} $G\vee H$
of two vertex-disjoint graphs $G$ and $H$ is obtained from $G\cup H$ by adding all
edges between $V(G)$ and $V(H)$. We shall use the following characterization of
joins admitting a nowhere-zero $3$-flow. 
We then apply it to complete multipartite graphs and explain
how joins arise in the study of $P_4$-free graphs. 

\begin{theorem}[Luko\v{t}ka and Rollov\'a, {\cite{LukotkaRollova2013}}]
\label{thm:join-3-flow}
 Let \(G\) and \(H\) be nonempty loopless graphs. If one factor is \(K_1\) and the other has an isolated vertex, then \(G\vee H\) admits no nowhere-zero flow. In all other cases, \(G\vee H\) admits a nowhere-zero \(3\)-flow unless, up to symmetry, one of the following conditions holds. In each exceptional case, \(G\vee H\) has flow number \(4\).
\begin{enumerate}
\item $G=K_1$, $H$ has no isolated vertices, and some component of $H$
is an odd-circuit-tree, meaning that every block of that component
is an odd cycle.
\item $G=K_1\cup K_2$ and $H=nK_1$ for some $n\ge2$.
\item $G=K_2$ and $H=nK_2$ for some $n\ge1$.
\item $G=2K_1$ and $H=K_1\cup nK_2$ for some $n\ge1$.
\end{enumerate}
\end{theorem}

For later use, let
\begin{equation}\label{eq:join-exceptions}
\begin{aligned}
\mathcal F={}&\{(K_2\cup K_1)\vee mK_1\colon m\ge2\}
\cup\{K_2\vee nK_2\colon n\ge1\}\cup\{2K_1\vee(K_1\cup pK_2)\colon p\ge1\}.
\end{aligned}
\end{equation}
By \Cref{thm:join-3-flow}, a join whose factors each have at least two
vertices admits a nowhere-zero $3$-flow if and only if it is not
isomorphic to any  graph in $\mathcal F$. 

We first record the consequences for a bipartite factor joined to an isolated vertex.

\begin{corollary}\label{fnd:bipartite-cone}
If $F$ is a bipartite graph without isolated vertices, then $K_1\vee F$
admits a nowhere-zero $3$-flow.
\end{corollary}

\begin{proof}
If $V(F)=\varnothing$, then $K_1\vee F=K_1$, and the empty assignment
is a nowhere-zero $3$-flow. 
Otherwise, since $F$ is a bipartite graph without isolated vertices, every component of $F$ contains at least 
an edge
 and has no odd cycles, then none of its components is an
odd-circuit-tree. The result follows from \Cref{thm:join-3-flow} (1).
\end{proof}

We  recall the following result on complete bipartite graphs,
which is recorded in \cite{LukotkaRollova2013}.

\begin{theorem}[Shahmohamad, \cite{Shahmohamad2002}]
\label{lem:complete-bipartite-3-flow}
Every complete bipartite graph $K_{m,n}$ with $m,n\ge2$ admits a
nowhere-zero $3$-flow. 
\end{theorem}

For later reference, we collect this result and the case of two
vertices joined by parallel edges in the following corollary.

\begin{corollary}\label{fnd:bipartite}
A graph consisting of two vertices joined by $m\ge2$ parallel edges
has a nowhere-zero $3$-flow. Every complete bipartite graph $K_{p,q}$
with $p,q\ge2$ also has a nowhere-zero $3$-flow.
\end{corollary}

\begin{proof}
By \Cref{fnd:operations}, two parallel edges form a $\Z_3$-connected
graph, and adding the remaining edges preserves $\Z_3$-connectivity.
Hence the resulting graph has a nowhere-zero $3$-flow. The complete 
bipartite case follows from \Cref{lem:complete-bipartite-3-flow}.
\end{proof}

We next apply \Cref{thm:join-3-flow} to complete multipartite graphs.
When the graph has order at least four, $2$-edge-connectivity excludes a part containing all but one vertex and allows a join decomposition with both factors of order at least two.

\begin{lemma}\label{fnd:multipartite}
Every $2$-edge-connected complete multipartite simple graph other than $K_4$ admits a nowhere-zero $3$-flow. In particular, every $2$-edge-connected 
$(K_2\cup K_1)$-free graph other than $K_4$ has a nowhere-zero $3$-flow. 
\end{lemma}

\begin{proof}
Let $G$ be a nontrivial $2$-edge-connected complete multipartite simple graph, and let
$n=|V(G)|$. Then $\delta(G)\ge 2$. 
If $n=3$, then $G=K_3$, which has a nowhere-zero $3$-flow.
Suppose that $n\ge4$. Every part has at most $n-2$ vertices, since
each vertex has degree at least $2$. We can therefore divide the
parts into two groups, each containing at least two vertices in
total. If some part has at least two vertices, choose that part as
one group and all remaining parts as the other. If every part is a
singleton, choose two parts as one group and the remaining parts as
the other. The subgraphs induced by the two groups give a join
decomposition of $G$ with both factors of order at least two.

By \Cref{thm:join-3-flow}, it suffices to show that $K_4$ is the only
complete multipartite graph in $\mathcal F$. 
 For any edge \(xy\in E(G)\) and any vertex \(z\in V(G)\setminus\{x,y\}\), the vertices \(x\) and \(y\) lie in different parts, so at least one of \(xz\) and \(yz\) belongs to \(E(G)\). Thus, every complete multipartite
graph is $(K_2\cup K_1)$-free. 
In  all graphs of  type $(K_2\cup K_1)\vee mK_1$, the first factor induces
$K_2\cup K_1$. In all graphs of  type $K_2\vee nK_2$ with $n\ge2$, one edge
of the matching and one endvertex of another induce $K_2\cup K_1$.
In all graphs of  type $2K_1\vee(K_1\cup pK_2)$, the second factor contains
an induced $K_2\cup K_1$. The only remaining graph is
$K_2\vee K_2=K_4$, which has a flow number of $4$ by
\Cref{thm:join-3-flow}. This proves the first conclusion.

For the second conclusion, let $H$ be a 2-edge-connected  $K_1\cup K_2$-free graph. We have that $H$ is $(K_2\cup K_1)$-free if and only
if its complement $\overline{H}$ is $P_3$-free. 
Since every component of a $P_3$-free graph 
is complete,  
$\overline{H}$ is a disjoint union of complete graphs, 
so 
$H$ is complete multipartite. 
By applying the above conclusion, if $H\ncong K_4$, then $H$ admits a nowhere-zero 3-flow. 
\end{proof}

The same shortest path argument shows that every connected $P_3$-free 
graph is complete. This observation and \Cref{fnd:multipartite}
give the following corollary.

\begin{corollary}\label{fnd:universal-forbidden}
For $H\in\{P_3,K_2\cup K_1\}$, every $2$-edge-connected $H$-free graph
other than $K_4$ has a nowhere-zero $3$-flow.
\end{corollary}


Complete multipartite graphs also arise when the forbidden graph is $Z_1$. 

\begin{theorem}[Olariu, \cite{Olariu1988}]
\label{thm:olariu-z1-free}A graph is $Z_1$-free if and only if each of its components is $K_3$-free or complete multipartite.
\end{theorem}

In particular, every connected $Z_1$-free graph containing a triangle
is complete multipartite. Thus \Cref{fnd:multipartite} applies to
such a graph whenever it is $2$-edge-connected and is not isomorphic to $K_4$.

We finally turn to $P_4$-free graphs. 
The following theorem of Seinsche gives a join decomposition of connected $P_4$-free graphs. 

\begin{theorem}[Seinsche, \cite{Seinsche1974}]\label{Seinsche}
A graph $G$ of order at least two is $P_4$-free if and only if,
for every $S\subseteq V(G)$ with $|S|\ge2$, $G[S]$
or $\overline{G[S]}$ is disconnected.
\end{theorem}

\begin{lemma}\label{p4:join}
If $G$ is a connected $P_4$-free graph of order at least two, then
$\overline G$ is disconnected.
\end{lemma}


\subsection{Ramsey bounds and large cliques}\label{sec:ramsey-cliques}

For $rK_1$-free graphs of sufficiently large order, we use the following bound to obtain a
clique of prescribed order.

\begin{theorem}[Erd\H{o}s and Szekeres, \cite{ErdosSzekeres1935}]
\label{fnd:ramsey}
Let $R(a,b)$ be the least integer such that every graph with at least
$R(a,b)$ vertices contains an independent set of size $a$ or a complete
subgraph of order $b$. For all positive integers $a$ and $b$,
\[
R(a,b)\le\binom{a+b-2}{a-1}.
\]
\end{theorem}

\section{Forbidden subgraphs that guarantee a nowhere-zero 3-flow}
\label{sec:sufficient}

We prove the sufficient conditions in the order given in \Cref{thm:main}.

For \Cref{thm:case1}, consider $\{K_{1,3},K_2\cup K_3\}$-free graphs.
Once the graph contains $K_5$ as a subgraph, \Cref{fnd:small-cores}
guarantees a $\Z_3$-connected subgraph. The next lemma extends this
subgraph to the whole graph using the $(K_3\cup K_2)$-free condition
and the minimum degree condition.

\begin{lemma}\label{rem:k5core}
Let $G$ be a $(K_3\cup K_2)$-free graph with  minimum degree   at least two.
If $G$ contains  $K_5$ as a subgraph, then $G$ is $\Z_3$-connected.
\end{lemma}

\begin{proof}
Suppose that $G$ is a $(K_3\cup K_2)$-free graph with $\delta(G)\ge 2$.
Let $Q$ be the vertex set of $K_5$ in $G$. By
\Cref{fnd:small-cores}, $G[Q]$ is $\Z_3$-connected. Choose a vertex set $U$ which contains $Q$, maximal under inclusion, such that $G[U]$ is $\Z_3$-connected.
We show that $U=V(G)$.
Suppose that $U\neq V(G)$.
We first show that every $v\in V(G) \setminus U$ has at most one neighbor in $U$.

\emph{Claim: $|N_U(v)|\le 1$ and $N_{V(G)\setminus U}(v)=\emptyset$ for any vertex $v\in V(G) \setminus U$.}

\emph{Proof of Claim: }
By contradiction, suppose that  $v$ has at least two neighbors in $U$, which implies that $e(v,U)\ge 2$, then two edges from $v$ to $U$ would make $G[U \cup \{v\}]$  $\Z_3$-connected by \Cref{fnd:operations}(2), it  would allow us to add it to $U$, contradicting maximality.
Thus every vertex outside $U$ has at most one neighbor in $U$, and hence at most one in $Q$.

If there exists a vertex $v'\in V(G) \setminus U$ such that $vv'\in E(G)$, then $v,v'$ would have at most two neighbors in $Q$ altogether since $|N_U(v)|\le 1$.
Three of the remaining vertices of $Q$ induce a $K_3$ and they are not adjacent to $\{v,v'\}$, giving us an induced $K_3\cup K_2$, a contradiction. \qed

By the claim, every vertex outside $U$ has degree at most one. Since $\delta(G)\ge 2$, no such vertex exists.
Hence $U=V(G)$, and $G$ is $\Z_3$-connected.
\end{proof}

We now prove the sufficient condition for
$\{K_{1,3},K_2\cup K_3\}$-free graphs.

\begin{theorem}\label{rem:clawtriEdge}
Every $2$-edge-connected $\{\claw,K_2\cup K_3\}$-free graph of order at least $61$ admits a nowhere-zero $3$-flow.
\end{theorem}

\begin{proof}
Let $G$ be a $2$-edge-connected $\{\claw,K_3\cup K_2\}$-free graph with $|V(G)|\ge 61$.
If $G$ contains a clique $K_5$, then \Cref{rem:k5core} gives the result, $G$ is $\Z_3$-connected. Otherwise, each neighborhood has neither an independent set of size three since $G$ is  $K_{1,3}$-free nor a clique of size four since $G$ is $K_5$-free.
By \Cref{fnd:ramsey},
\(
 \Delta(G)\le R(3,4)-1\le\binom52-1=9.
\)

If $G$ is $K_3$-free, then each neighborhood is an independent set; and if there exists a vertex $v$ has at least three neighbors, then $v$ and any three of its neighbors $N(v)$ induce a $K_{1,3}$, a contradiction. Then every vertex has degree two because $G$ is $2$-edge-connected. Thus $G$ is a cycle and has a nowhere-zero $2$-flow.

Suppose instead that $A$ is the vertex set of a triangle, and let $X=N[A]$. Each vertex of $A$ has at most $\Delta(G)-2$ neighbors outside $A$, so
\(
 |X|\le3+3(\Delta(G)-2)=3\Delta(G)-3.\)
We claim that $V(G)\setminus X$ is independent. Otherwise,
 since an edge in $G[V(G)\setminus X]$ would have no edge to $A$,  we get an induced $K_3\cup K_2$ together with a $K_3$ on $A$, a contradiction. Hence $V(G)\setminus X$ is independent.
 Since $\delta(G)\ge2$, every vertex of $V(G)\setminus X$ has at least two neighbors in $X$. Since $G$ is $K_{1,3}$-free, each vertex of $X$ has at most two neighbors in $V(G)\setminus X$.
 Therefore
\[
 2|V(G)\setminus X|\le e(X,V(G)\setminus X)\le2|X|,\  
 |V(G)|\le2|X|\le6\bigl(\Delta(G)+1\bigr)\le6R(3,4)\le60.
\]
This contradicts $|V(G)|\ge61$ and we have proved the theorem. 
\end{proof}

For \Cref{thm:case2}, we consider $\{P_4,Z_1\}$-free graphs.

\begin{theorem}\label{p4:positive}
Every $2$-edge-connected $\{P_4,Z_1\}$-free graph other than $K_4$ has a nowhere-zero $3$-flow.
\end{theorem}

\begin{proof}
Let $G$ be a $2$-edge-connected $\{P_4,Z_1\}$-free graph. The one-vertex graph admits the empty flow, so we may assume that $\delta(G)\ge2$.
If $G$ contains a triangle, then it is complete multipartite by \Cref{thm:olariu-z1-free}. By \Cref{fnd:multipartite}, the only graph in this class with no nowhere-zero $3$-flow is $K_4$.

Now assume that $G$ is $K_3$-free. \Cref{p4:join} gives a join of two nonempty graphs. Both factors are independent, since an edge of one factor and a vertex of the other would induce a $K_3$. Thus $G$ is complete bipartite, and both parts have at least two vertices since $\delta(G)\ge2$. By \Cref{fnd:bipartite}, $G$ admits a nowhere-zero $3$-flow.
\end{proof}

We next prove the sufficient condition in \Cref{thm:case3}.
By Olariu~\cite{Olariu1988}, every connected $Z_1$-free graph
is either complete multipartite or $K_3$-free.

\begin{theorem}\label{rem:Z1clawiso}
Every $2$-edge-connected $\{Z_1,\claw\cup K_1\}$-free graph of order
at least $15$ admits a nowhere-zero $3$-flow.
\end{theorem}

\begin{proof}
Let $G$ be a $2$-edge-connected $\{Z_1,\claw\cup K_1\}$-free graph of order at least $15$.  
If $G$ contains a $K_3$, then it is complete multipartite by \Cref{thm:olariu-z1-free}. By \Cref{fnd:multipartite}, the only graph in this class with no nowhere-zero $3$-flow is $K_4$. Since $|V(G)|\ge15$, we have $G\ne K_4$.

Now we assume that $G$ is $K_3$-free. We first show that $G$ is bipartite if  some vertex $v$ has degree at least five. Let
\(
 A=N(v), B=V(G)\setminus A. 
\)
Since $G$ is $K_3$-free, $A$ is independent.
Every  $w\in B\setminus\{v\}$ is nonadjacent to $v$.
We claim that $w$ has at least $|A|-2$ neighbors in $A$. Otherwise, suppose that $w$ has at most $|A|-3$ neighbors in $A$, then we can assume that
$w$ is nonadjacent to three vertices $\{w_1,w_2,w_3\}$ of $A$. It follows that $G[\{v;w_1,w_2,w_3\}]\cong K_{1,3}$.
Since $E(w,\{v,w_1,w_2,w_3\})=\emptyset$, we get $G[\{v;w_1,w_2,w_3,w\}]\cong K_{1,3}\cup K_1$, a contradiction.
Thus, $|N(w)\cap A|\ge |A|-2.$
Now let us take any two vertices $w,z\in B\setminus\{v\}$. Then the  common neighbors of $w,z$ in $A$ satisfying  \[
\begin{aligned}
|N(w)\cap N(z)\cap A|
\ge |N(w)\cap A|+|N(z)\cap A|-|A|
\ge 2(|A|-2)-|A|
=|A|-4
\ge1.
\end{aligned}
\]
 Let $u$ be the common neighbor of $w,z$.
 If $wz\in E(G)$, then $G[\{w,z,u\}]\cong K_3$, which contradicts to the fact that $G$ is $K_3$-free.
 Thus $B\setminus\{v\}$ is independent. Since $v$ has no neighbor in $B\setminus\{v\}$, $B$ is also independent, and therefore $G$ is bipartite.

Thus, if $G$ is not bipartite, then $\Delta(G)\le4$. If $\Delta(G)\le2$, then $G$ is a cycle because it is $2$-edge-connected, and it has a nowhere-zero $2$-flow. Otherwise, choose a vertex $u$ of degree at least three and let $\{u_1,u_2,u_3\}$ be its neighbors. Since $G$ is $K_3$-free, the four vertices $\{u; u_1,u_2,u_3\}$ induce a $\claw$ $C$. Since $G$ is $(\claw\cup K_1)$-free, every vertex outside $C$ has a neighbor in $C$. Counting the edges from $C$ to the other vertices, we obtain
\[
 |V(G)|
 \le |V(C)|+\sum_{v\in V(C)}\bigl(d_G(v)-d_C(v)\bigr)
 \le4+4\Delta(G)-6
 \le14.
\]
This contradicts $|V(G)|\ge15$. It remains to consider bipartite graphs.

Assume now that $G$ is bipartite. Let $X,Y$ be its two parts, and let
$|X|=p$ and $|Y|=q$. Since $G$ is $2$-edge-connected, we have
$\delta(G)\ge2$, and hence $p,q\ge2$.

We first show that every vertex of degree at least three is adjacent to every vertex in the other part. Suppose that $x\in X$ has three
neighbors $y_1,y_2,y_3$ and a nonneighbor $y_0\in Y$. Since $Y$ is
independent, the vertices $x,y_1,y_2,y_3$ induce a $\claw$, and $y_0$
has no neighbor among these four vertices. Thus these five vertices
induce $K_{1,3}\cup K_1$, a contradiction. The same argument applies
to vertices in $Y$. Therefore every vertex has degree two or is
adjacent to every vertex in the other part.

If $p=2$, then every vertex of $Y$ is adjacent to both vertices of $X$
since $\delta(G)\ge2$. Hence $G=K_{2,q}$. The case $q=2$ is the same.
By \Cref{fnd:bipartite}, these graphs have a nowhere-zero $3$-flow.
We may therefore assume that $p,q\ge3$.

Call a vertex full if it is adjacent to every vertex in the other
part. Let $a$ and $b$ be the numbers of full vertices in $X$ and $Y$,
respectively. Since $p,q\ge3$, every full vertex has degree at least
three, and every other vertex has degree exactly two.

If $a\ge3$, then every vertex of $Y$ has at least three neighbors
in $X$, so every vertex of $Y$ is full. It follows that every vertex
of $X$ is also full. Thus $G=K_{p,q}$, which has a nowhere-zero
$3$-flow by \Cref{fnd:bipartite}. By symmetry, the same conclusion holds when $b\ge3$.

It remains to consider $0\le a,b\le2$. Let $X_0$ and $Y_0$ be the
sets of vertices of degree two in $X$ and $Y$, respectively.
Since $p,q\ge3$ and $a,b\le2$, both sets $X_0$ and $Y_0$ are nonempty.
Every vertex of $X_0$ is adjacent to all $b$ full vertices of $Y$,
so it has exactly $2-b$ neighbors in $Y_0$. Similarly, every vertex
of $Y_0$ has exactly $2-a$ neighbors in $X_0$.
We consider the possible values of $(a,b)$.

\medskip
\noindent\textit{Case 1: $(a,b)=(0,0)$.}

Every vertex has degree two. Since $G$ is connected, it is a cycle.
Direct all edges around the cycle and give each edge value $1$.
This gives a nowhere-zero $3$-flow.

\medskip
\noindent\textit{Case 2: $(a,b)=(0,1)$ or $(1,0)$.}

By symmetry, we may assume that $(a,b)=(0,1)$.
Let $v$ be the unique full vertex of $Y$.

Every vertex of $X$ has degree two. One of its neighbors is $v$,
and the other belongs to $Y_0$. Each vertex $y\in Y_0$ has two
neighbors in $X$, say $x_1,x_2$. These vertices form the
$4$-cycle
$
v x_1 y x_2 v.
$
The pairs of neighbors in $X$ belonging to distinct vertices of
$Y_0$ are disjoint, since every vertex of $X$ has exactly one
neighbor in $Y_0$. Thus $G-v$ is a disjoint union of paths of
length two, one for each vertex of $Y_0$.

These $4$-cycles meet only at $v$ and together contain every edge of $G$. Direct each cycle cyclically and give every edge value $1$. This gives a nowhere-zero $3$-flow.

\medskip
\noindent\textit{Case 3:
$(a,b)\in\{(0,2),(1,2),(2,0),(2,1)\}$.}

By symmetry, we may assume that $b=2$ and $a\le1$.
Every vertex of $X_0$ is adjacent to the two full vertices of $Y$.
Since its degree is two, it has no neighbor in $Y_0$. Hence
\(
E(X_0,Y_0)=\varnothing.
\)
However, $Y_0\neq \varnothing $, and every vertex of $Y_0$ must have
exactly $2-a\ge1$ neighbors in $X_0$. This is a contradiction.

\medskip
\noindent\textit{Case 4: $(a,b)=(1,1)$.}

Let $u\in X$ and $v\in Y$ be the full vertices.
Every vertex of $X_0$ has exactly one neighbor in $Y_0$, and every
vertex of $Y_0$ has exactly one neighbor in $X_0$. Thus the edges
between $X_0$ and $Y_0$ form a perfect matching.

For each matching edge $xy$, where $x\in X_0$ and $y\in Y_0$,
the graph contains the path
\(
uyxv.
\)
These paths have pairwise disjoint sets of internal vertices.
Together with the edge $uv$, all vertices and edges
of $G$ are contained. Subdivision preserves nowhere-zero $3$-flow of a graph. Now $G$ can be regarded as a subdivision of a multigraph with two vertices $u,v$ and $k=|X_0|+1\ge3$ parallel edges, which is $\mathbb{Z}_3$-connected and admits a nowhere-zero $3$-flow. Hence $G$ also admits a nowhere-zero $3$-flow.

\medskip
\noindent\textit{Case 5: $(a,b)=(2,2)$.}

Let $x_1,x_2$ be the full vertices of $X$, and let $y_1,y_2$ be
the full vertices of $Y$. These four vertices $\{x_1,x_2,y_1,y_2\}$ induce a $K_{2,2}$.

We have that every vertex of $X_0$ has exactly the two neighbors $y_1,y_2$.
Similarly, every vertex of $Y_0$ has exactly the two neighbors
$x_1,x_2$. In particular, there are no edges between $X_0$ and
$Y_0$.
Suppress all vertices of $X_0\cup Y_0$, and let $H$ be the resulting
multigraph. The graph $H$ consists of the four edges of the
$K_{2,2}$, together with $p-2$ parallel edges joining $y_1,y_2$
and $q-2$ parallel edges joining $x_1,x_2$.

If $p=q=3$, then $G$ has six vertices, contrary to $|V(G)|\ge15$.
Thus at least one of $p-2,q-2$ is at least two.
By symmetry, we may assume that $q-2\ge2$.
Choose two parallel edges joining $x_1,x_2$, and let $J$ be the
subgraph consisting of these edges and their endvertices.
By \Cref{fnd:operations}, $J$ is $\Z_3$-connected.
The vertex $y_1$ has the two edges $y_1x_1,y_1x_2$ joining it to
$J$. By \Cref{fnd:operations}, $H[\{y_1\}\cup V(J)]$ is $\Z_3$-connected.
And then we can then add $y_2$ and the edges
$y_2x_1,y_2x_2$ in the same way. The resulting subgraph contains
all four vertices of $H$ and is $\Z_3$-connected.

Adding the remaining edges preserves $\Z_3$-connectivity, again by Theorem 
\ref{fnd:operations}. Hence $H$ has a nowhere-zero $\Z_3$-flow.
Replace each edge of $H$ by the edge or path of $G$ from which it
came, keeping its direction and value along the whole path.
This gives a nowhere-zero $\Z_3$-flow on $G$.
By \Cref{fnd:lift-integer}, $G$ has a nowhere-zero $3$-flow.

\medskip
The five cases cover all nine pairs $0\le a,b\le2$.
Therefore $G$ has a nowhere-zero $3$-flow in the bipartite case.
 Thus every graph in the theorem with at least $15$ vertices has a nowhere-zero $3$-flow.
\end{proof}

In the bipartite part of the proof, the order bound is used only when $p=q=3$ in Case~5. Then $G=K_{3,3}-e$, and suppressing the two vertices of degree two gives $K_4$. Thus $K_{3,3}-e$ is the only bipartite exception.

For \Cref{thm:case4}, we use a subgraph isomorphic to $K_5^-$ or two vertices of degree two with the same neighborhood. 

\begin{lemma}
\label{two:absorption}
Let  $G$ be a $2K_2$-free graph with $\delta(G)\ge2$.
If $G$ contains a subgraph $K_5^-$,
then $G$ is $\Z_3$-connected.
\end{lemma}

\begin{proof}
Let $Q$ be the vertex set of  $K_5^-$. By \Cref{fnd:small-cores,fnd:operations}, $G[Q]$ is $\Z_3$-connected. Choose a vertex set $U$ which contains $Q$, maximal under inclusion, such that $G[U]$ is $\Z_3$-connected.
Now it suffices to prove $U=V(G)$.

If there exists a vertex $x\notin U$ such that $|N_U(x)|\ge 2$,
then
\Cref{fnd:operations} would imply that $G[U\cup\{x\}]$ is
$\mathbb Z_3$-connected. This contradicts the choice of $U$.
Thus every vertex outside $U$ has at most one neighbor in $U$.

Suppose that there exist vertices $u,v\notin U$ with $uv\in E(G)$, and let
\(
R=(N_G(u)\cup N_G(v))\cap Q.
\)
Since $Q\subseteq U$ and each of $u,v$ has at most one neighbor in $U$,
we have that $|R|\le2$. Hence $|Q\setminus R|\ge3$.
Since $G[Q]$ contains $K_5^-$, the graph induced by any three vertices of $Q$ has at least
two edges. We can therefore choose an edge $ab$ with $a,b\in Q\setminus R$.
By the definition of $R$, neither $u$ nor $v$ is adjacent to $a$ or $b$.
Since $u,v\notin U$ and $a,b\in Q\subseteq U$, $G[\{a,b,u,v\}]\cong 2K_2$, which contradicts the assumption that $G$ is $2K_2$-free.
It follows that $V(G)\setminus U$ is independent, and $N_G(x)\subseteq U$ for any $x\notin U$.
Now $d_{U}(x)=d_G(x)\ge\delta(G)\geq2$ contradicts the fact that $x$ has at most one neighbor in $U$. Hence $U=V(G)$, and $G$ is $\mathbb Z_3$-connected.
\end{proof}

In the next lemma, a pair of parallel edges plays the role of the clique in
\Cref{rem:k5core}.

\begin{lemma}
\label{two:twins}
Let  $G$ be a $2K_2$-free graph with $\delta(G)\ge2$.  If there exist distinct vertices $x,y$ satisfy
\(
 N_G(x)=N_G(y)=\{a,b\},
\)
then $G$ admits a nowhere-zero $3$-flow.
\end{lemma}

\begin{proof}
Let  $G$ be a  $2K_2$-free graph with $\delta(G)\ge2$.  Suppose that  there are distinct vertices $x,y$ such that
\(
 N_G(x)=N_G(y)=\{a,b\},
\)
then we get two internally vertex-disjoint $a-b$ paths $axb$ and $ayb$.
Replace the paths $axb$ and $ayb$ by two parallel edges $e$ and $e'$
joining $a$ and $b$, respectively.
By \Cref{fnd:operations}, this preserves the existence of a nowhere-zero
$3$-flow. The two parallel edges $e,e'$ form a $\mathbb Z_3$-connected subgraph $P$.
Contract this subgraph $P$ to a vertex $z$. We continue to use $z$ for the
vertex containing $a,b$ after any further contractions.
If $ab\in E(G)$, this edge becomes a loop and is deleted.

Let $S=V(G)\setminus\{a,b,x,y\}$. For each edge $uv\in E(G[S])$,
at least one of $u,v$ is adjacent to $a$ in $G$.
Otherwise, since $N_G(x)=\{a,b\}$, the vertices $a,x,u,v$ would
induce exactly the two edges $ax$ and $uv$, which is isomorphic to $2K_2$, a contradiction.
The same argument with $bx$ shows that at least one of $u,v$ is
adjacent to $b$ in $G$.

We partition $S$ into four sets according to adjacency in the original graph:
let $C$ consist of the common neighbors of $a,b$, let $A$ consist of the
vertices adjacent to $a$ but not $b$, let $B$ consist of the vertices
adjacent to $b$ but not $a$, and let $D$ consist of the vertices adjacent
to neither $a$ nor $b$.
The preceding paragraph shows that every edge of $G[S\setminus C]$
joins $A$ to $B$. In particular, $G[A\cup B]$ is bipartite,
and every neighbor in $G$ of a vertex in $D$ belongs to $C$.

Recall that $z$ is the new vertex obtained by contracting $\{x,y,a,b\}$. Each vertex $c\in C$ has two edges incident with $z$, coming from $ca$ and $cb$.
Contract a pair of these edges to identify $c$ with $z$, and repeat this process for every vertex of $C$. After these contractions, every edge incident
with a vertex of $D$ joins it to $z$.

These contractions do not change the degree of any vertex not yet
identified with $z$, with parallel edges counted separately.
Indeed, an edge incident to a vertex being contracted becomes an edge to $z$
and is not deleted. Every loop created by a contraction is at $z$.
Also, suppressing $x,y$ did not change the degree of any vertex of $S$.
Thus every remaining vertex other than $z$ has degree at least two.
In particular, each vertex of $D$ has at least two edges incident to $z$.
Contract a pair of these edges to identify it with $z$.

Continue to identify a vertex with $z$ whenever it has at least two
edges incident to $z$, by contracting a pair of those edges.
Each pair is $\mathbb Z_3$-connected by \Cref{fnd:operations},
and each contraction reduces the number of vertices.
Let $H$ be the graph when no such vertex remains.

If $H$ has a vertex other than $z$, let $F=H-z$.
Every vertex of $F$ comes from $A\cup B$, and the edges between these
vertices are unchanged from $G$. Hence $F$ is bipartite.
Each vertex of $F$ has at least one edge incident to $z$, coming from its
original edge incident to $a$ or $b$. Since no further contraction is possible,
it has exactly one edge to $z$. Its degree in $H$ is at least two,
so it has a neighbor in $F$. Thus $F$ has no isolated vertices and
$H=K_1\vee F$. By \Cref{fnd:bipartite-cone}, $H$ has a nowhere-zero
$3$-flow. If only $z$ remains, then $H$ has no edges, and the empty
assignment is a nowhere-zero $3$-flow. 


Since subdivision and contracting a $\mathbb{Z}_3$-connected subgraph preserve a nowhere-zero $3$-flow of $G$, we can recover a nowhere-zero $3$-flow of $G$ from the nowhere-zero $3$-flow of $H$.  
\end{proof}


To apply \Cref{two:twins} we need a large independent set. We recall a
bound of Wagon~\cite{Wagon1980} and include the short argument.

\begin{lemma}\label{two:coloring}

 If $G$ is a $2K_2$-free graph with clique number $k$, then
$\chi(G)\le2^k-1$.
\end{lemma}

\begin{proof}
Let $G$ be a $2K_2$-free graph and every clique of $G$ has at most $k$ vertices.
We use induction on $k$. For $k=1$, the graph is edgeless and one color suffices.
 Let $k\ge 2$, and assume that the result holds
for every $2K_2$-free graph $H$ with every clique of $H$  has at most $k-1$ vertices.
If $G$ has no edges, the result again holds. Otherwise, choose an
edge $ab$ and let
\(
X=N_G(a), Y=N_G(b)\setminus X,
Z=V(G)\setminus(X\cup Y).
\)
We find that  $V(G)$ is partitioned into $X,Y,Z$. Since $ab\in E(G)$, we have
$b\in X$ and $a\in Y$, therefore every vertex of $Z$ is different from
$a,b$ and is adjacent to neither of them.

Every clique in $G[X]$, together with $a$, induces a clique in $G$.
Hence every clique of $G[X]$ has at most $k-1$ vertices.
Similarly,
we have that every clique of $G[Y]$ has at most $k-1$ vertices.
We claim that $Z$ is independent. Otherwise,
suppose that  $uv\in E(G[Z])$, then the four vertices $a,b,u,v$ induce exactly
the two edges $ab$ and $uv$. This contradicts the assumption that
$G$ is $2K_2$-free.

Since  $G$ is $2K_2$-free, both $G[X]$ and $G[Y]$
$2K_2$-free.
By the induction hypothesis, each has a proper coloring
with at most $2^{k-1}-1$ colors. Use disjoint sets of colors for
$G[X]$ and $G[Y]$, and give every vertex of $Z$ one new color.
Vertices in different sets receive different colors, so this gives
a proper coloring of $G$ with at most
\(
2(2^{k-1}-1)+1=2^k-1
\)
colors. This completes the induction.
\end{proof}

For a $\{K_5,2K_2\}$-free graph, \Cref{two:coloring} with $k=4$ gives the following corollary.

\begin{corollary}\label{two:coloring_coro}
   Every $\{K_5, 2K_2\}$-free graph has a proper coloring with at most $15$ colors.
\end{corollary}
We now use a largest color class to find two vertices as in \Cref{two:twins}.
\begin{theorem}\label{two:positive}
For each integer $t\ge2$, let
$
N(t)=15\bigl(15(t-1)+12\bigr). 
$ 
Every $\{2K_2,K_{2,t}\}$-free graph $G$ with  $\delta(G)\ge2$
and $|V(G)|\ge N(t)$ admits a nowhere-zero $3$-flow.
\end{theorem}

\begin{proof}
If $G$ contains $K_5$, then it contains $K_5^-$ as a subgraph,
so \Cref{two:absorption} gives a nowhere-zero $3$-flow.
We may therefore assume that every clique of $G$ has at most four vertices.
By \Cref{two:coloring_coro}, choose a proper coloring of $G$
with at most $15$ colors. By averaging, there exists a  color class $I$ such that
\(
|I|\ge\frac{|V(G)|}{15}\ge15(t-1)+12.
\)
For each $v\notin I$, write $N_I(v)=N_G(v)\cap I$.

Let $u,v\notin I$ be distinct nonadjacent vertices.
We claim that $N_I(u)\subseteq N_I(v)$ or $N_I(v)\subseteq N_I(u)$ when $uv\notin E(G)$. Otherwise, there exist vertices $i,j$ satisfying
\(
i\in N_I(u)\setminus N_I(v), j\in N_I(v)\setminus N_I(u).
\)
Since $uv\notin E(G)$ and $I$
is independent, the only edges among them are $ui$ and $vj$, which  induce a $2K_2$, a contradiction.

Let
\(
C=\{v\in V(G)\setminus I:|N_I(v)|\ge t\}.
\)
We show that $C$ is a clique. Suppose that $u,v\in C$ are distinct
and nonadjacent. By the preceding paragraph, we may assume that
$N_I(u)\subseteq N_I(v)$ symmetrically. Choose $t$ vertices $\{x_1,x_2,\cdots,x_t\}$  in $N_I(u)$,
then we have that $x_ix_j\notin E(G), ux_i\in E(G),vx_i\in E(G)$ for any $\{i,j\}\subseteq \{1,2,\cdots, t\}$.
Since $uv \notin E(G)$, $G[\{u,v;x_1,x_2,\cdots, x_t\}]\cong K_{2,t}$,
a contradiction. Hence $C$ is a clique, and $|C|\le4$.

Let $L=V(G)\setminus(I\cup C)$. Each vertex of $L$ has at most
$t-1$ neighbors in $I$.
Intersect $L$ with the color classes of the
chosen coloring, and denote the nonempty intersections by
$L_1,\ldots,L_r$, where $r\le15$.
For each $s$, choose $w_s\in L_s$
with $|N_I(w_s)|$ as large as possible.
Since $L_s$ is independent,
the neighborhoods in $I$ of any two of its vertices are comparable
by inclusion.
The choice of $w_s$ therefore gives
$N_I(v)\subseteq N_I(w_s)$ for every $v\in L_s$. Thus
\(
\left|\bigcup_{v\in L_s}N_I(v)\right|
=|N_I(w_s)|\le t-1.
\)
It follows that
\(
\left|\bigcup_{v\in L}N_I(v)\right|\le r(t-1)\le15(t-1).
\)
This inequality also holds when $L$ is empty.

Set
\(
J=I\setminus\bigcup_{v\in L}N_I(v).
\)
Then $|J|\ge12$.
For any $j\in J$,
$N_I(j)=\varnothing$
since
$I$ is independent and $N_L(j)=\varnothing$ by the definition of $J$,
then $N_G(j)\subseteq C$.
Since $\delta(G)\geq 2$, $|N_G(j)|\ge 2$.
Therefore, a set of size at most four has at most
\(
\binom42+\binom43+\binom44=11
\)
subsets of size at least two. Since $|J|\ge12$, there are distinct
vertices $x,y\in J$ such that
\(
N_G(x)=N_G(y)=U\subseteq C
\) for $|U|\ge2$.

If $|U|=2$, \Cref{two:twins} gives a nowhere-zero $3$-flow on $G$.
If $|U|\ge3$, choose three vertices of $U$. They form a triangle,
since $C$ is a clique. Both $x$ and $y$ are adjacent to all three,
whereas $x$ and $y$ are nonadjacent, since they belong to $I$.
These five vertices therefore induce a $K_5-e$.
\Cref{two:absorption} again gives a nowhere-zero $3$-flow on $G$.
This completes the proof.
\end{proof}

It remains to prove \Cref{thm:case5,thm:case6,thm:case7}. 
In each case, Ramsey’s theorem gives a large clique. 
In \Cref{thm:case5} we use
the stronger assumption $\alpha(G)\le2$ to show that the vertices outside a maximal
$\Z_3$-connected subgraph form a clique of order at most two.

\begin{lemma}\label{ind:j3clique}
Let $a\ge3$ be an integer, and let $q=\max\{5,a+3\}$.
Every $2$-edge-connected $\{3K_1,K_3\cup K_a\}$-free graph containing $K_q$
admits a nowhere-zero $3$-flow.
\end{lemma}

\begin{proof}
Suppose that there exists a $2$-edge-connected $\{3K_1,K_3\cup K_a\}$-free graph $G$ containing $K_q$ for $q=\max\{5,a+3\}$.
Let $Q$ be the vertex set of $K_q$.
Since $q\ge5$, \Cref{fnd:small-cores} shows that $G[Q]$ is
$\mathbb Z_3$-connected.
Choose $U\supseteq Q$, maximal under inclusion,
such that $G[U]$ is $\mathbb Z_3$-connected, and put $L=V(G)\setminus U$.
If there exists a vertex $v\in L$ such that $e(v,G[U])\ge 2$,
then
\Cref{fnd:operations} would allow us to add it to $U$.
This contradicts the choice of $U$. Thus every vertex of $L$ has
at most one neighbor in $U$.

We first show that $L$ is a clique. If there are  $x,y\in L$ such that $xy\notin E(G)$,
 then together they would have at most two neighbors
in $Q$.
Since $|Q|\ge5$,
there exists a $z\in Q$ such that $xz,yz\notin E(G)$, it follows that $G[\{x,y,z\}]\cong 3K_1$, a contradiction.
Let $k=|L|$ and $t=e(U,L)$.
If $L\neq \varnothing$, then the cut between $L$ and $U$ has at least two edges, since $G$ has no bridge. Hence $2\le t\le k$ in this case.

We claim that $k\le2$. Otherwise, choose three vertices of $L$. They form a triangle and together have at most three neighbors in $Q$. Since $q-3\ge a$, this triangle and $a$ of their common nonneighbors in $Q$ induce $K_3\cup K_a$, a contradiction.

If $k=0$, then $G=G[U]$ is already $\mathbb Z_3$-connected.
The case $k=1$ contradicts $2\le t\le k$.
If $k=2$, then $t=2$.
Write $L=\{x,y\}$, and let $u,v\in U$ be
the unique neighbors in $U$ of $x,y$, respectively. Orient the
three edges as $u\to x\to y\to v$.
Both $x$ and $y$ have one incoming and one outgoing edge, so their
boundaries are zero. This  also holds if $u=v$.

Give the three edges value $1$ in $\Z_3$. Let $c(w)$ be their contribution at $w\in U$. Then $\sum_{w\in U}c(w)=0$. The $\Z_3$-connectivity of $G[U]$ gives nonzero values on its edges with boundary $-c(w)$ at each $w$. By \Cref{fnd:lift-integer}, $G$ admits a nowhere-zero $3$-flow.
\end{proof}

For \Cref{thm:case7}, the exclusion of $L_b$ forces a large clique to dominate $G$.

\begin{lemma}\label{ind:j2core}
Let $b\ge3$ be an integer, and let $q=\max\{5,2b\}$.
Every connected $L_b$-free graph containing $K_q$
is $\Z_3$-connected.
\end{lemma}

\begin{proof}
Let $Q=V(K_q)$.
Put
\(
A=\{v\in V(G)\setminus Q:d_Q(v)\ge2\},
H=G[Q\cup A], L=V(G)\setminus V(H).
\)
Since $q\ge5$, \Cref{fnd:small-cores} shows that $G[Q]$ is $\Z_3$-connected. Since $e(v,G[Q])\ge 2$ for any $v\in A$,
$G[\{v\}\cup Q]$ is $\Z_3$-connected by \Cref{fnd:operations}, it follows that we can add the vertices of $A$ one at a time,
therefore, $H$ is $\Z_3$-connected.
Every vertex of $L$ has
at most one neighbor in $Q$. If $L$ is empty, the proof is complete.

We claim that every vertex $u$ outside $Q$ with a neighbor in $Q$ has at most $b-2$ nonneighbors in $Q$. Otherwise, one neighbor and $b-1$ nonneighbors of $u$ in $Q$, together with $u$, induce $L_b$. Thus $d_Q(u)\ge q-b+2\ge b-1$ and $d_Q(u)\ge2$. In particular, no vertex of $L$ has a neighbor in $Q$.

If $x\in L$ is adjacent to $u\in A$, choose $b-1$ neighbors of $u$ in $Q$. Together with $u$ they induce a $K_b$, and $x$ is adjacent only to $u$ in this clique. This gives an induced $L_b$, a contradiction. Hence no edge joins $V(H)$ to $L$. Since $G$ is connected, $L$ is empty and $G=H$ is $\Z_3$-connected.
\end{proof}

We now prove the sufficient conditions in \Cref{thm:case5,thm:case6,thm:case7}, in that order.

\begin{theorem}\label{ind:sufficient}
The following statements hold.
\begin{enumerate}[label=\textup{(\arabic*)},ref=\thetheorem\textup{(\arabic*)}]
\item\label[theorem]{ind:sufficient-three} For each integer $a\ge3$, every $2$-edge-connected $\{3K_1,K_3\cup K_a\}$-free graph of order at least $R\bigl(3,\max\{5,a+3\}\bigr)$ admits a nowhere-zero $3$-flow.

\item\label[theorem]{ind:sufficient-four} Let $r\ge4$ be an integer. For each integer $a\ge2$, every $2$-edge-connected $\{rK_1,K_2\cup K_a\}$-free graph of order at least $R\bigl(r,\max\{5,a+2\}\bigr)$ is $\Z_3$-connected.
\item\label[theorem]{ind:sufficient-five} 
Let $r\ge3$ be an integer. 
For each integer $b\ge3$, every connected $\{rK_1,L_b\}$-free graph of order at least $R\bigl(r,\max\{5,2b\}\bigr)$ is $\Z_3$-connected.
\end{enumerate}
\end{theorem}

\begin{proof}
For conclusion (1), the graph has no independent set of size three, so \Cref{fnd:ramsey} gives a clique of order $\max\{5,a+3\}$, and \Cref{ind:j3clique} now gives a nowhere-zero $3$-flow.

For conclusion (2), the same bound holds more generally for $\{rK_1,K_c\cup K_a\}$-free graphs with $r\ge3$, $1\le c\le2$ and $a\ge c$. Let $G$ be such a $2$-edge-connected graph of order at least $R\bigl(r,\max\{5,a+2\}\bigr)$. By \Cref{fnd:ramsey}, $G$ contains a clique $Q$ of order $\max\{5,a+2\}$. By \Cref{fnd:small-cores}, $Q$ is $\Z_3$-connected. Choose $U\supseteq V(Q)$, maximal under inclusion, such that $G[U]$ is $\Z_3$-connected. By \Cref{fnd:operations}(2), every vertex outside $U$ has at most one neighbor in $U$. If $xy$ is an edge outside $U$, then at least $a$ vertices of $Q$ are adjacent to neither $x$ nor $y$. Thus $G$ contains an induced $K_2\cup K_a$, and hence an induced $K_c\cup K_a$, a contradiction. It follows that $G-U$ is independent. Since $\delta(G)\ge2$, no vertex outside $U$ can have all its neighbors in $U$ and at most one such neighbor. Hence $G=G[U]$ is $\Z_3$-connected.

For conclusion (3), there is no independent set of size $r$, so \Cref{fnd:ramsey} gives a clique of order $\max\{5,2b\}$. By \Cref{ind:j2core}, the graph is $\Z_3$-connected and hence has a nowhere-zero $3$-flow.
\end{proof}

\section{Proofs of the main results}\label{sec:obstructions}

In this section, we firstly construct some families of $2$-edge-connected graphs $G_i, i=1,\cdots,12$ of arbitrarily large
order with no nowhere-zero $3$-flow (see \Cref{fig:counterexample-families}). 
And then we use these graphs to prove necessity in \Cref{thm:single,thm:main}. 

\subsection{Counterexample graph families}\label{sec:counterexamples}

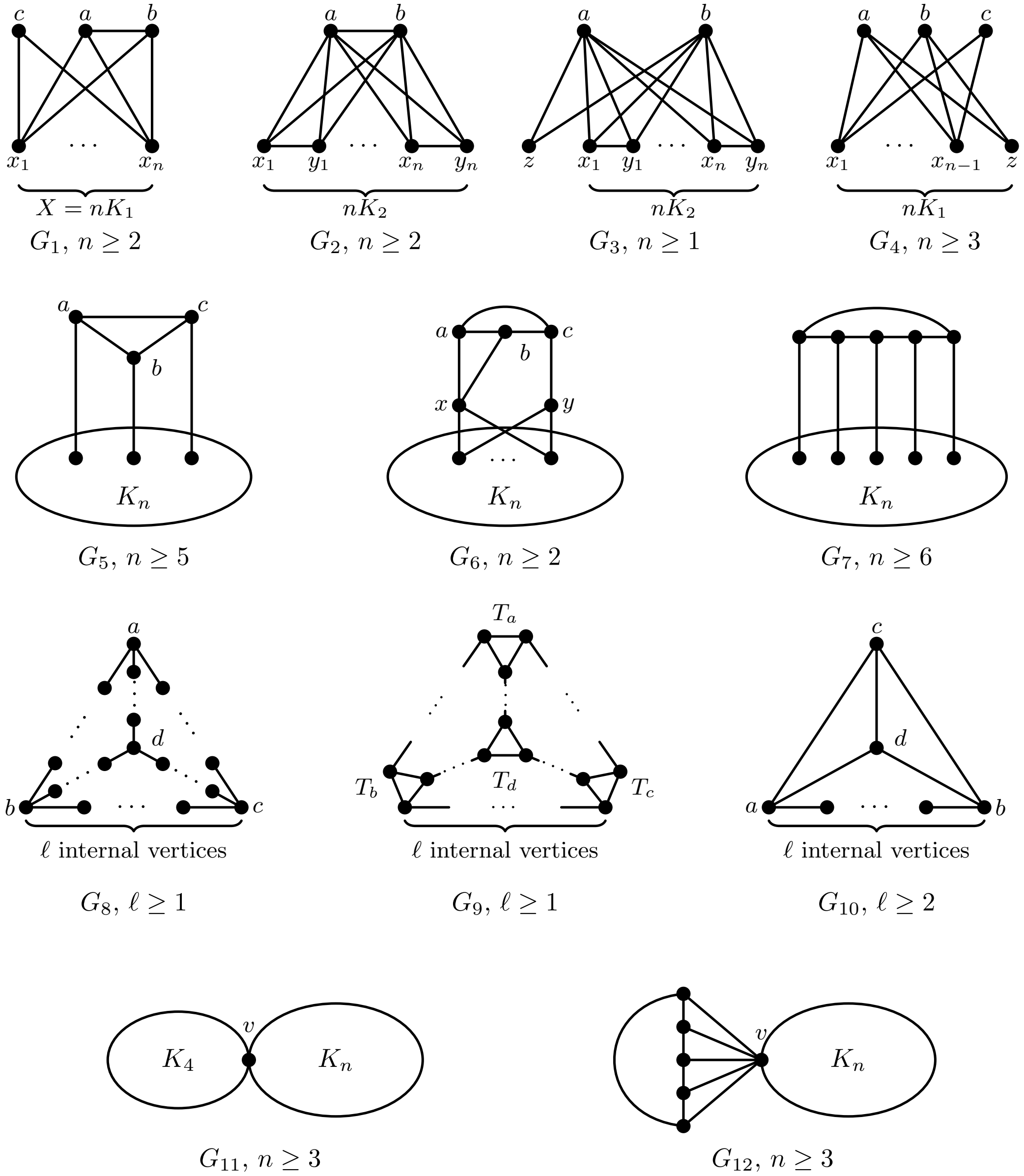
\begin{figure}[htbp]
  \centering
\begin{tikzpicture}[obs/base]
  \begin{scope}[xshift=-5.65cm,yshift=8.9cm,x=.78cm,y=1cm,name prefix=g1-]
  \node[obs/vertex] (c) at (-1.15,1.55) {};
  \node[obs/vertex] (a) at (0,1.55) {};
  \node[obs/vertex] (b) at (1.15,1.55) {};
  \node[obs/vertex] (xfirst) at (-1.15,0) {};
  \node[obs/vertex] (xlast) at (1.15,0) {};
  \draw[obs/edge] (a)--(b);
  \foreach \u in {a,b,c}{
    \draw[obs/edge] (\u)--(xfirst) (\u)--(xlast);
  }
  \node[obs/label,above,yshift=2pt] at (a) {$a$};
  \node[obs/label,above,yshift=2pt] at (b) {$b$};
  \node[obs/label,above,yshift=2pt] at (c) {$c$};
  \node[obs/label,below,yshift=-2pt] at (xfirst) {$x_1$};
  \node[obs/label,below,yshift=-2pt] at (xlast) {$x_n$};
  \node at (0,0) {$\cdots$};
  \draw[obs/edge,decorate,decoration={brace,mirror,amplitude=4pt}]
    (-1.15,-.53)--(1.15,-.53);
  \node[obs/note] at (0,-.84) {$X=nK_1$};
  \node[obs/title] at (0,-1.30) {$G_1$, $n\ge2$};
  \end{scope}
  \begin{scope}[xshift=-1.88cm,yshift=8.9cm,x=.78cm,y=1cm,name prefix=g2-]
  \node[obs/vertex] (a) at (-.6,1.55) {};
  \node[obs/vertex] (b) at (.6,1.55) {};
  \node[obs/vertex] (xfirst) at (-1.75,0) {};
  \node[obs/vertex] (yfirst) at (-.8,0) {};
  \node[obs/vertex] (xlast) at (.8,0) {};
  \node[obs/vertex] (ylast) at (1.75,0) {};
  \draw[obs/edge] (a)--(b) (xfirst)--(yfirst) (xlast)--(ylast);
  \foreach \u in {a,b}{
    \foreach \v in {xfirst,yfirst,xlast,ylast}{
      \draw[obs/edge] (\u)--(\v);
    }
  }
  \node[obs/label,above,yshift=2pt] at (a) {$a$};
  \node[obs/label,above,yshift=2pt] at (b) {$b$};
  \node[obs/label,below,yshift=-2pt] at (xfirst) {$x_1$};
  \node[obs/label,below,yshift=-2pt] at (yfirst) {$y_1$};
  \node[obs/label,below,yshift=-2pt] at (xlast) {$x_n$};
  \node[obs/label,below,yshift=-2pt] at (ylast) {$y_n$};
  \node at (0,0) {$\cdots$};
  \draw[obs/edge,decorate,decoration={brace,mirror,amplitude=4pt}]
    (-1.75,-.53)--(1.75,-.53);
  \node[obs/note] at (0,-.84) {$nK_2$};
  \node[obs/title] at (0,-1.30) {$G_2$, $n\ge2$};
  \end{scope}
  \begin{scope}[xshift=1.88cm,yshift=8.9cm,x=.78cm,y=1cm,name prefix=g3-]
  \node[obs/vertex] (a) at (-1.05,1.55) {};
  \node[obs/vertex] (b) at (1.05,1.55) {};
  \node[obs/vertex] (z) at (-2,0) {};
  \node[obs/vertex] (xfirst) at (-.95,0) {};
  \node[obs/vertex] (yfirst) at (-.2,0) {};
  \node[obs/vertex] (xlast) at (1.2,0) {};
  \node[obs/vertex] (ylast) at (1.95,0) {};
  \draw[obs/edge] (xfirst)--(yfirst) (xlast)--(ylast);
  \foreach \u in {a,b}{
    \foreach \v in {z,xfirst,yfirst,xlast,ylast}{
      \draw[obs/edge] (\u)--(\v);
    }
  }
  \node[obs/label,above,yshift=2pt] at (a) {$a$};
  \node[obs/label,above,yshift=2pt] at (b) {$b$};
  \node[obs/label,below,yshift=-2pt] at (z) {$z$};
  \node[obs/label,below,yshift=-2pt] at (xfirst) {$x_1$};
  \node[obs/label,below,yshift=-2pt] at (yfirst) {$y_1$};
  \node[obs/label,below,yshift=-2pt] at (xlast) {$x_n$};
  \node[obs/label,below,yshift=-2pt] at (ylast) {$y_n$};
  \node at (.5,0) {$\cdots$};
  \draw[obs/edge,decorate,decoration={brace,mirror,amplitude=4pt}]
    (-.95,-.53)--(1.95,-.53);
  \node[obs/note] at (.5,-.84) {$nK_2$};
  \node[obs/title] at (0,-1.30) {$G_3$, $n\ge1$};
  \end{scope}
  \begin{scope}[xshift=5.65cm,yshift=8.9cm,x=.78cm,y=1cm,name prefix=g4-]
  \node[obs/vertex] (a) at (-1.05,1.55) {};
  \node[obs/vertex] (b) at (0,1.55) {};
  \node[obs/vertex] (c) at (1.05,1.55) {};
  \node[obs/vertex] (xfirst) at (-1.5,0) {};
  \node[obs/vertex] (xlast) at (0.55,0) {};
  \node[obs/vertex] (z) at (1.5,0) {};
  \foreach \u in {a,b,c}{
    \draw[obs/edge] (\u)--(xfirst) (\u)--(xlast);
  }
  \draw[obs/edge] (a)--(z) (b)--(z);
  \node[obs/label,above,yshift=2pt] at (a) {$a$};
  \node[obs/label,above,yshift=2pt] at (b) {$b$};
  \node[obs/label,above,yshift=2pt] at (c) {$c$};
  \node[obs/label,below,yshift=-2pt] at (xfirst) {$x_1$};
  \node[obs/label,below,yshift=-2pt] at (xlast) {$x_{n-1}$};
  \node[obs/label,below,yshift=-2pt] at (z) {$z$};
  \node at (-.4,0) {$\cdots$};
  \draw[obs/edge,decorate,decoration={brace,mirror,amplitude=4pt}]
    (-1.5,-.53)--(1.5,-.53);
  \node[obs/note] at (0,-.84) {$nK_1$};
  \node[obs/title] at (0,-1.30) {$G_4$, $n\ge3$};
  \end{scope}
  \begin{scope}[xshift=-5.0cm,yshift=4.65cm,x=1cm,y=1cm,name prefix=g5-]
  \coordinate (a) at (-.78,1.95);
  \coordinate (b) at (0,1.40);
  \coordinate (c) at (.78,1.95);
  \coordinate (qa) at (-.78,.05);
  \coordinate (qb) at (0,.05);
  \coordinate (qc) at (.78,.05);
  \draw[obs/edge] (0,-.20) ellipse [x radius=1.58cm,y radius=.66cm];
  \draw[obs/edge] (a)--(b)--(c)--(a);
  \draw[obs/edge] (a)--(qa) (b)--(qb) (c)--(qc);
  \foreach \v in {a,b,c,qa,qb,qc}
    \node[obs/vertex] at (\v) {};
  \node[obs/label,above left] at (a) {$a$};
  \node[obs/label,anchor=west] at (.16,1.27) {$b$};
  \node[obs/label,above right] at (c) {$c$};
  \node at (0,-.48) {$K_n$};
  \node[obs/title] at (0,-1.30) {$G_5$, $n\ge5$};
  \end{scope}
  \begin{scope}[xshift=0cm,yshift=4.65cm,x=1cm,y=1cm,name prefix=g6-]
  \coordinate (a) at (-.62,1.75);
  \coordinate (b) at (0,1.75);
  \coordinate (c) at (.62,1.75);
  \coordinate (x) at (-.62,.76);
  \coordinate (y) at (.62,.76);
  \coordinate (qfirst) at (-.62,.05);
  \coordinate (qlast) at (.62,.05);
  \draw[obs/edge] (0,-.20) ellipse [x radius=1.58cm,y radius=.66cm];
  \draw[obs/edge] (a)--(b)--(c);
  \draw[obs/edge] (a) .. controls (-.40,2.20) and (.40,2.20) .. (c);
  \draw[obs/edge] (a)--(x)--(b) (c)--(y);
  \foreach \u in {x,y}
    \foreach \v in {qfirst,qlast}
      \draw[obs/edge] (\u)--(\v);
  \foreach \v in {a,b,c,x,y,qfirst,qlast}
    \node[obs/vertex] at (\v) {};
  \node[obs/label,left,xshift=-2pt] at (a) {$a$};
  \node[obs/label,anchor=west] at (.12,1.48) {$b$};
  \node[obs/label,right,xshift=2pt] at (c) {$c$};
  \node[obs/label,left,xshift=-2pt] at (x) {$x$};
  \node[obs/label,right,xshift=2pt] at (y) {$y$};
  \node[obs/note] at (0,.02) {$\cdots$};
  \node at (0,-.48) {$K_n$};
  \node[obs/title] at (0,-1.30) {$G_6$, $n\ge2$};
  \end{scope}
  \begin{scope}[xshift=5.0cm,yshift=4.65cm,x=1cm,y=1cm,name prefix=g7-]
  \foreach \i/\xx in {1/-1.04,2/-.52,3/0,4/.52,5/1.04}{
    \coordinate (v\i) at (\xx,1.68);
    \coordinate (q\i) at (\xx,.05);
  }
  \draw[obs/edge] (0,-.20) ellipse [x radius=1.75cm,y radius=.66cm];
  \draw[obs/edge] (v1)--(v2)--(v3)--(v4)--(v5);
  \draw[obs/edge] (v1) .. controls (-.64,2.20) and (.64,2.20) .. (v5);
  \foreach \i in {1,...,5}{
    \draw[obs/edge] (v\i)--(q\i);
    \node[obs/vertex] at (v\i) {};
    \node[obs/vertex] at (q\i) {};
  }
  \node at (0,-.48) {$K_n$};
  \node[obs/title] at (0,-1.30) {$G_7$, $n\ge6$};
  \end{scope}
  \begin{scope}[xshift=-5.0cm,yshift=0cm,x=1cm,y=1cm,name prefix=g8-]
  \coordinate (a) at (0,2.20);
  \coordinate (b) at (-1.45,0);
  \coordinate (c) at (1.45,0);
  \coordinate (d) at (0,.80);
  \foreach \u/\v in {a/b,a/c,a/d,b/c,b/d,c/d}{
    \coordinate (first) at ($(\u)!.27!(\v)$);
    \coordinate (last) at ($(\u)!.73!(\v)$);
    \draw[obs/edge] (\u)--(first) (last)--(\v);
    \path (first)--node[midway,sloped,font=\small] {$\cdots$} (last);
    \node[obs/vertex] at (first) {};
    \node[obs/vertex] at (last) {};
  }
  \foreach \v in {a,b,c,d}{\node[obs/vertex] at (\v) {};}
  \node[obs/label,above,yshift=2pt] at (a) {$a$};
  \node[obs/label,left,xshift=-2pt] at (b) {$b$};
  \node[obs/label,right,xshift=2pt] at (c) {$c$};
  \node[obs/label,anchor=west] at (.16,.94) {$d$};
  \draw[draw=black,line width=.95pt,decorate,
        decoration={brace,mirror,amplitude=4pt}]
    (-1.45,-.18)--(1.45,-.18);
  \node[obs/note,below] at (0,-.32) {$\ell$ internal vertices};
  \node[obs/title] at (0,-1.30) {$G_8$, $\ell\ge1$};
  \end{scope}
  \begin{scope}[xshift=0cm,yshift=0cm,x=1cm,y=1cm,name prefix=g9-]
  \coordinate (ab) at (-.28,2.30);
  \coordinate (ac) at (.28,2.30);
  \coordinate (ad) at (0,1.82);
  \coordinate (ba) at (-1.55,.48);
  \coordinate (bc) at (-1.35,0);
  \coordinate (bd) at (-1.05,.38);
  \coordinate (ca) at (1.55,.48);
  \coordinate (cb) at (1.35,0);
  \coordinate (cd) at (1.05,.38);
  \coordinate (da) at (0,1.15);
  \coordinate (db) at (-.28,.70);
  \coordinate (dc) at (.28,.70);
  \draw[obs/edge] (ab)--(ac)--(ad)--cycle
                  (ba)--(bc)--(bd)--cycle
                  (ca)--(cb)--(cd)--cycle
                  (da)--(db)--(dc)--cycle;
  \foreach \u/\v in {ab/ba,ac/ca,ad/da,bc/cb,bd/db,cd/dc}{
    \coordinate (first) at ($(\u)!.22!(\v)$);
    \coordinate (last) at ($(\u)!.78!(\v)$);
    \draw[obs/edge] (\u)--(first) (last)--(\v);
    \path (first)--node[midway,sloped,font=\scriptsize] {$\cdots$} (last);
  }
  \foreach \v in {ab,ac,ad,ba,bc,bd,ca,cb,cd,da,db,dc}{
    \node[obs/vertex] at (\v) {};
  }
  \node[obs/label,above,yshift=3pt] at (0,2.30) {$T_a$};
  \node[obs/label,left,xshift=-2pt] at (-1.55,.26) {$T_b$};
  \node[obs/label,right,xshift=2pt] at (1.55,.26) {$T_c$};
  \node[obs/label,below,yshift=-4pt] at (0,.70) {$T_d$};
  \draw[draw=black,line width=.95pt,decorate,
        decoration={brace,mirror,amplitude=4pt}]
    (-1.35,-.18)--(1.35,-.18);
  \node[obs/note,below] at (0,-.32) {$\ell$ internal vertices};
  \node[obs/title] at (0,-1.30) {$G_9$, $\ell\ge1$};
  \end{scope}
  \begin{scope}[xshift=5.0cm,yshift=0cm,x=1cm,y=1cm,name prefix=g10-]
\coordinate (a) at (-1.45,0);
  \coordinate (b) at (1.45,0);
  \coordinate (c) at (0,2.20);
  \coordinate (d) at (0,.80);
  \coordinate (first) at ($(a)!.27!(b)$);
  \coordinate (last) at ($(a)!.73!(b)$);
  \draw[obs/edge] (a)--(c)--(b) (a)--(d)--(b) (c)--(d)
                  (a)--(first) (last)--(b);
  \path (first)--node[midway,font=\small] {$\cdots$} (last);
  \foreach \v in {a,b,c,d,first,last}{\node[obs/vertex] at (\v) {};}
  \node[obs/label,left,xshift=-2pt] at (a) {$a$};
  \node[obs/label,right,xshift=2pt] at (b) {$b$};
  \node[obs/label,above,yshift=2pt] at (c) {$c$};
  \node[obs/label,anchor=west] at (.16,.94) {$d$};
  \draw[draw=black,line width=.95pt,decorate,
        decoration={brace,mirror,amplitude=4pt}]
    (-1.45,-.18)--(1.45,-.18);
  \node[obs/note,below] at (0,-.32) {$\ell$ internal vertices};
  \node[obs/title] at (0,-1.30) {$G_{10}$, $\ell\ge2$};
  \end{scope}
  \begin{scope}[xshift=-3.45cm,yshift=-3.40cm,name prefix=g11-]
    \draw[obs/edge] (-.95,0) ellipse [x radius=.95cm,y radius=.65cm];
    \draw[obs/edge] (1.17,0) ellipse [x radius=1.17cm,y radius=.76cm];
    \node at (-.95,0) {$K_4$};
    \node at (1.17,0) {$K_n$};
    \node[obs/vertex] (v) at (0,0) {};
    \node[obs/label,above] at (0,.30) {$v$};
    \node[obs/title] at (.15,-1.35) {$G_{11}$, $n\ge3$};
  \end{scope}
  \begin{scope}[xshift=3.45cm,yshift=-3.40cm,name prefix=g12-]
    \coordinate (v) at (0,0);
    \foreach \i/\yy in {1/.89,2/.445,3/0,4/-.445,5/-.89}
      \coordinate (r\i) at (-1.05,\yy);
    \draw[obs/edge] (r1)--(r2)--(r3)--(r4)--(r5);
    \draw[obs/edge] (r5) .. controls (-2.29,-.76) and (-2.29,.76) .. (r1);
    \foreach \i in {1,...,5}{
      \draw[obs/edge] (v)--(r\i);
      \node[obs/vertex] at (r\i) {};
    }
    \draw[obs/edge] (1.17,0) ellipse [x radius=1.17cm,y radius=.76cm];
    \node at (1.17,0) {$K_n$};
    \node[obs/vertex] at (v) {};
    \node[obs/label,above] at (0,.20) {$v$}; 
    \node[obs/title] at (.15,-1.35) {$G_{12}$, $n\ge3$};
  \end{scope}
\end{tikzpicture}
  \caption{Some classes of graphs with no nowhere-zero 3-flow.}
  \label{fig:counterexample-families}
\end{figure}

The families $G_1,\ldots,G_{10}$ are the $2$-connected graphs. The graphs in $G_{11}$ and $G_{12}$ have a cut vertex.
The first three families
are among the joins studied by Luko\v{t}ka and
Rollov\'a~\cite{LukotkaRollova2013} and listed in $\mathcal{F}$. The constructions are shown in
\Cref{fig:counterexample-families}. We briefly show
that none of these graphs admits a nowhere-zero $3$-flow.

\medskip\noindent\phantomsection\label{obs:g1}$\bullet$ $G_1=(K_2\cup K_1)\vee nK_1$, for $n\ge2$.

Let $a,b,c$ be the vertices in the first factor, with $ab$ its only edge,
and let $X$ be the independent set in the other factor. Suppose that
$G_1$ has a modulo $3$-orientation. Since each vertex of $X$ has
degree $3$, it is a source or a sink. Its three edges contribute the
same value to $|E^+|-|E^-|$ at $a,b,c$. Let $\sigma\in\Z_3$ be the sum
of these values over $X$. The condition at $c$ gives $\sigma=0$.
At $a$, the edge $ab$ then gives a nonzero value, a contradiction.
Thus all graphs of type $G_1$ have no nowhere-zero $3$-flow.

\medskip\noindent\phantomsection\label{obs:g2}$\bullet$ $G_2=K_2\vee(nK_2)$, for $n\ge2$.

Let $a,b$ be the vertices of the $K_2$ part. In a modulo $3$
orientation, the endvertices $x,y$ of each matching edge have degree
$3$, so one is a source and the other is a sink. Thus the contributions
of $ax,ay$ at $a$ cancel. This holds for every matching edge, leaving
only the nonzero contribution of $ab$ at $a$, a contradiction. Hence all graphs of type $G_2$ have no nowhere-zero $3$-flow. 

\medskip\noindent\phantomsection\label{obs:g3}$\bullet$ $G_3=2K_1\vee(K_1\cup nK_2)$, for $n\ge1$.

Let $a,b$ be the vertices in the first part, and let $z$ be the
isolated vertex in the second part. As in $G_2$, the endvertices of
each matching edge are a source and a sink in any modulo $3$
orientation. Their contributions at $a$ cancel, leaving only the
nonzero contribution of $az$, a contradiction. Thus all graphs of type $G_3$ have no
nowhere-zero $3$-flow.

\medskip\noindent\phantomsection\label{obs:g4}$\bullet$ $G_4=K_{3,n}-e$, for $n\ge3$.

Let $a,b,c$ be the vertices in the part of size $3$, and let $z$
be the vertex in the other part such that $cz$ is the deleted edge.
In a modulo $3$-orientation, each of the other $n-1$ vertices in that
part is a source or a sink. As in $G_1$, their total contribution is
the same value $\sigma\in\Z_3$ at $a,b,c$. The condition at $c$
gives $\sigma=0$, leaving only the nonzero contribution of $az$ at
$a$, a contradiction. Hence all graphs of type $G_4$ have no nowhere-zero $3$-flow.

\medskip\noindent\phantomsection\label{obs:g5}$\bullet$ $ G_5$ is the graph obtained from  a clique $K_n\ (n\ge 5)$ and  a triangle $abc$, joined by three edges with pairwise distinct endvertices. 

Since $a,b,c$ have degree $3$ and form a triangle,
\Cref{fnd:degree-three} shows that all graphs of type $G_5$ have no nowhere-zero
$3$-flow.

\Needspace{4\baselineskip}
\medskip\noindent\phantomsection\label{obs:g6}$\bullet$ $G_6$ is the graph obtained from a $K_n\ (n\ge2)$, a $2K_1=\{x,y\}$, and a $K_3$ $abc$, such that $x,y$  are adjacent to every vertex of $K_n$ and $\{xa,xb,yc\}\subseteq E(G)$. There are no other edges between these three graphs. 

Since each vertex of $abc$ has degree $3$,
\Cref{fnd:degree-three} shows that all graphs of type $G_6$ have no nowhere-zero
$3$-flow.

\Needspace{4\baselineskip}
\medskip\noindent\phantomsection\label{obs:g7}$\bullet$ $G_7$ is the graph obtained from a clique $K_n$ ($n\ge6$) and a cycle $C_5$, 
 joined by five edges with pairwise distinct endvertices.

Since all vertices of the $5$-cycle have degree $3$,
\Cref{fnd:degree-three} shows that all graphs of type $G_7$  have no nowhere-zero
$3$-flow.

\Needspace{4\baselineskip}
\medskip\noindent\phantomsection\label{obs:g8}$\bullet$ $G_8$ is the graph obtained by  
subdividing every edge of $K_4$ exactly $\ell$ times, where $\ell\ge1$. 

The first and last internal vertices shown are the same vertex when $\ell=1$. 
The four original vertices have degree $3$, and all new vertices have degree $2$. Hence $\Delta(G_8)=3$. Each cycle comes from a cycle of $K_4$, with every edge replaced by a path of length $\ell+1$. Since the shortest cycles of $K_4$ are triangles, the girth of $G_8$ is $3(\ell+1)$, which will be used in the following part to find the necessary conditions. 

We claim that subdivision does not change whether a graph has a nowhere-zero $3$-flow. 
To prove this, we choose edge directions so that all flow values are positive. At each vertex of degree $2$, one incident edge enters and the other leaves, and so both have the same flow value. Thus each path replacing an edge is directed from one end to the other, and all its edges have the same value. Replacing this path with the original edge gives a nowhere-zero $3$-flow on the original graph. Conversely,
give every edge of the path the direction and value of the original edge. Since $K_4$ has no nowhere-zero $3$-flow by
\Cref{fnd:degree-three}, neither does $G_8$.

\Needspace{4\baselineskip}
\medskip\noindent\phantomsection\label{obs:g9}$\bullet$ $G_9$ is obtained from a $K_4$ by replacing each vertex of $K_4$ with a triangle, and then joining the three edges formerly incident to that vertex to distinct vertices of the triangle, 
and finally subdividing each of the six edges between distinct triangles exactly $\ell$ ($\ell \ge 1$) times. 

Let $H$ be the resulting cubic graph of order $12$ before subdivision. Since $H$ is cubic and contains a triangle, it has no nowhere-zero
$3$-flow by \Cref{fnd:degree-three}. The subdivision argument for
$G_8$ shows that all graphs of type $G_9$ have no nowhere-zero $3$-flow.

\Needspace{4\baselineskip}
\medskip\noindent\phantomsection\label{obs:g10}$\bullet$ $G_{10}$ is the graph obtained by subdividing one edge of $K_4$  $\ell$ times and leaving the other edges unchanged, where $\ell\ge2$. 

The same subdivision argument shows that $G_{10}$ has no nowhere-zero
$3$-flow.

\Needspace{4\baselineskip}
\medskip\noindent\phantomsection\label{obs:g11}$\bullet$ $G_{11}$ is the graph obtained by identifying a vertex of $K_4$ with a vertex of $K_n$, for $n\ge3$.

Let $v$ be the common vertex. Every edge of $G_{11}$ lies on a triangle. The three vertices of $K_4-v$ have degree $3$ and form a triangle, so \Cref{fnd:degree-three} shows that all graphs of type $G_{11}$ have no nowhere-zero $3$-flow.


\Needspace{4\baselineskip}
\medskip\noindent\phantomsection\label{obs:g12}$\bullet$ $G_{12}$ is the graph obtained by identifying the hub of the wheel $W_5=K_1\vee C_5$ with a vertex of $K_n$, for $n\ge3$.

Every edge of $G_{12}$ lies on a cycle. Since all vertices of the $5$-cycle have degree $3$,  \Cref{fnd:degree-three} shows that all graphs of type $G_{12}$ have no nowhere-zero $3$-flow. 


\subsection{\texorpdfstring{The proof of  \Cref{thm:single}}{Proof of  the single-graph theorem}}\label{nec:section-1}


\medskip
\noindent\textbf{The sufficiency part.}
 \Cref{fnd:universal-forbidden} gives a nowhere-zero $3$-flow for every $2$-edge-connected $H$-free graph except possibly $K_4$, when $H=P_3$ or $H=K_2\cup K_1$. Thus $n_0=5$ suffices.\qed

\medskip
\noindent\textbf{The necessity part.}
Conversely, assume $H$ is an induced graph of all sufficiently large graphs of types $G_i$, $i=1,\cdots,12$ (See \Cref{fig:counterexample-families}). It suffices to show $H$ must be $P_3$ or $K_2\cup K_1$.

Suppose first that $H$ is
connected.
Since the girth of all graphs of type $G_8$ tends to infinity, $H$ is a
tree, otherwise, every graph of type $G_8$ of girth greater than $|V(H)|$ would
be $H$-free, a contradiction.
It is evident that all graphs of type $G_5$ are $K_{1,3}$-free, then $H$ is a path.
Since $\alpha(G_5)=2$ and $\alpha(P_5)=3$, 
we find that the maximal induced path in every graph of type $G_5$ is $P_4$, then $H$ is an induced subgraph of $P_4$.
Since the graph $G_1$ is $P_4$-free,
$H\neq P_4$,
we have that $H$ is an induced subgraph of $P_3$.

If $H$ is disconnected,
then  $H$ is independent or isomorphic to $K_2\cup K_1$ since $H$ is an induced subgraph of all graphs of type $G_1$.
Since
$\alpha(G_5)=2$ and $H$ is the graph of order at least 3,  $H\neq rK_1$, then $H$ is an induced subgraph of $K_1\cup K_2$.

In both cases, $H= P_3$ or $H= K_2\cup K_1$.\qed

\subsection{\texorpdfstring{The proof of  \Cref{thm:main}}{Proof of  the forbidden-pair  theorem}}\label{nec:section—2}


\medskip
\noindent\textbf{The sufficiency part.}
For sufficiency, \Cref{rem:clawtriEdge} gives \Cref{thm:case1}.
Based on \Cref{p4:positive}, we have established  \Cref{thm:case2}.
\Cref{rem:Z1clawiso} gives \Cref{thm:case3}, and
\Cref{two:positive} gives \Cref{thm:case4}. Finally,
\Cref{ind:sufficient-three} gives \Cref{thm:case5}, 
\Cref{ind:sufficient-four} gives \Cref{thm:case6}, and \Cref{ind:sufficient-five} gives \Cref{thm:case7}.
This gives a nowhere-zero $3$-flow for
every sufficiently large graph in the required class.
\qed

\medskip
\noindent\textbf{The necessity part.}
For necessity,
let $S$ and $T$ be graphs of order at least three other than $P_3$ and $K_1\cup K_2$,
let $n_0$ be such that every $2$-edge-connected
$\{S,T\}$-free graph of order at least $n_0$ has a nowhere-zero
$3$-flow.
 Then all graphs of types $G_i, i = 1,..., 12$ (See \Cref{fig:counterexample-families}), of order large enough contain either $S$ or $T$ as an induced subgraph.
 We first consider the pairs for which
both $S$ and $T$ are connected. We then consider forbidden subgraphs $\{S,T\}$ with one
connected graph and an edge in the other, $\{S,T\}$ with an independent
graph, and $\{S,T\}$ with two disconnected graphs that both contain edges.
These four cases cover all forbidden pairs $\{S,T\}$.
In what follows, all members of these families are taken to have order at least $n_0$.

\medskip\noindent
\textit{Case 1: Both $S$ and $T$ are connected.}

We first claim that either $S$ or $T$ is a tree.
Suppose, to the contrary, that neither $S$ nor $T$ is  a tree,
then both $S$ and $T$ contain cycles.
However,
 every graph of type $G_8$ is both $S$-free and $T$-free since
\(
 3(\ell+1)>\max\{|V(S)|,|V(T)|\}
\) for sufficiently large $\ell$.
Its order can also be made at least $n_0$, a
contradiction.

In the rest of the proof,  we assume (up to symmetry) that $S$ is  a tree. Next we divide the proof into several cases according to the maximum degree of $S$. When the maximum degree is at least $t\geq 3$, we can assume $S$ contains a star $K_{1,t}$ as an induced subgraph. When the maximum degree is $2$, $S$ is clearly a path.

Assume first that $\Delta(S)\ge 3$, then $S$ contains $K_{1,3}$ as an induced subgraph.
All graphs of types $G_5$, $G_6$, $G_9, G_{10}$ and $G_{11}$ are $K_{1,3}$-free, then they must contain $T$ as an induced subgraph.  
If $T$ is a tree, then $T$ is an induced subgraph of the unique maximal tree $P_3$ in $G_{11}$, a contradiction. 
Now suppose that $T$ contains a cycle. Since $T$ is an induced subgraph
of $G_{11}$ and the only induced cycle in all graphs pof type $G_{11}$ is a triangle, $T$ contains a $K_3$. Moreover, because $T$ is also an induced
subgraph of $G_{10}$, we have $\Delta(T)\le 3$ and $\omega(T)\le 3$. 
If $T$ is a clique, then $T\cong K_3$. Otherwise, since $T$ is connected
and $G_{11}\cong K_1\vee(K_3\cup K_{n-1})$, we have
$T\cong K_1\vee(K_a\cup K_b)$ for some $1\le a\le 3$ and $b\ge 1$.
The presence of a triangle implies that $\max\{a,b\}\ge 2$.
Let $v$ be the vertex corresponding to the $K_1$ in the join.
Then $a+b=d_T(v)\le 3$, so $\{a,b\}=\{1,2\}$. Thus
$T\cong K_1\vee(K_1\cup K_2)\cong Z_1$. 
Thus $S$ is an induced graph of all graphs of type $G_4, G_8$ since $G_4,G_8$ is $K_3$-free.
Note that the  maximal induced tree
of all graphs of type $G_4$ is either a path or a star.  It follows from $\Delta(S)\ge 3$ that $S$ is a star.  Since $\Delta(G_8)=3$, $S=K_{1,3}$.   Observe that $K_{1,3}$ is an induced subgraph of $K_{1,3}\cup K_1$ and $T$ is an induced subgraph of $Z_1$, yielding \Cref{thm:case3}. 

It remains to consider a tree $S$ that is a path. We may assume that $S$ is not $P_3$ by \Cref{thm:single} and thus $S=P_s (s\ge 4)$. 
Since all graphs of types $G_1,G_2,G_3,G_{11}$ are $P_4$-free,  they contain $T$ as an induced subgraph.
Since $T$ is connected and has order at least three,
we discuss whether $T$ contains a cycle.
If $T$ is acyclic, then the unique maximal induced tree in all graphs of type $G_{11}$ is $P_3$, a contradiction. 
Thus, only the case where $T$ contains a cycle needs to be considered. Notice that the unique common induced cycle of $G_1,G_2,G_3,G_{11}$ is $K_3$, and the induced subgraph that contains $K_3$ but is $C_4$-free in all graphs of type $G_1$ is either $(K_1\cup K_2)\vee K_1$ (which is exactly $Z_1$) or $K_2\vee qK_1(q\ge 1)$. Since $T$ is an induced subgraph of $G_3$ and $G_{11}$, then either $T= K_2\vee K_1$ (which is exactly $K_3$), 
or $T=Z_1$. 
Thus $S$ is an induced graph of all graphs of type $G_4$ since $G_4$ is $K_3$-free. 
Note that the  maximal induced path
of all graphs of type $G_4$ is $P_4$.
Since $K_3$ is an induced subgraph of $Z_1$, therefore, $\{S,T\}\preceq\{P_4,Z_1\}$, as in \Cref{thm:case2}. 

\medskip\noindent
\textit{Case 2: $S$ is connected, and $T$ is disconnected and  not an independent set.}

We may choose this order when exactly one forbidden graph is
connected and the other contains an edge, and recall that every graph in $G_i\ (i=1,\cdots, 12)$  contains either $S$ or $T$ as an induced subgraph. 
Since the disconnected graph $T$  contains an edge and is not an induced subgraph of $K_1\cup K_2$, all graphs of type $G_1$ is $T$-free, it follows that  $S$ is an induced subgraph of $G_1$.
Then, for $q\ge 1$, the graph $S$ has one of the four
forms: $K_{1,q}$, $K_{2,q}$, $K_2\vee qK_1$, $(K_1\cup K_2)\vee qK_1$.

Assume first that $S=K_{1,t}$, where $t\ge3$ by the hypotheses.
Observe that all the graphs of types  $G_5$, $G_6$, $G_9$, $G_{10}$ and $G_{11}$ are $\claw$-free and thus  $S$-free. Since all graphs of type $G_5$ are $3K_1$-free, $\omega(T)\le \alpha(T)\le 2$, then only $\omega(T)= 2$ should be considered by $T$ is disconnected. Assume that $T$ has two components $H_1,H_2$.
Since $\alpha(T)\le2$, both $H_1$ and $H_2$ are cliques. It follows from $T$ is induced in $G_9$ that both $H_1$ and $H_2$ have order at most three.
Thus the possibilities for $T$ are $2K_2,\ K_3\cup K_1,\ K_3\cup K_2,\ 2K_3$. Since all graphs of type $G_{10}$ are $2K_3$-free, $T$ is an induced subgraph of $2K_2,\ K_3\cup K_1,\ K_3\cup K_2$.
When $t=3$, we have $T$ is an induced subgraph of $K_2\cup K_3$ since $K_1\cup K_3$ and  $2K_2$ are induced subgraphs of $K_2\cup K_3$. Thus
\Cref{thm:case1} holds. 
If $t\ge4$, then every graph of type $G_8$ is $S$-free and therefore contains $T$ as an induced subgraph.
Since the girth of $G_8$ tends to infinity, $T$ contains no cycles. Hence $T=2K_2$. Since $K_{1,t}$ is an induced subgraph of $K_{2,t}$, \Cref{thm:case4} holds.

Assume now that $S$ is not a star. First let
$T=K_{1,t}\cup K_1$ for some $t\ge2$. Then all graphs of type $G_1,G_2,G_5,G_{11}$ are $T$-free, they must contain $S$ as an induced subgraph.
As stated above, the four forms from $G_1$ and the fact that $G_2$ is
$C_4$-free imply that $S$ is a star, a $Z_1$, or a $K_2\vee qK_1$. 
Since all the graphs of type $G_5$ are $K_4^-$-free,
$K_2\vee qK_1$ requires $q=1$.
It follows from $S$ is not a star that $S$ is $K_3$ or $Z_1$. 
In particular,
$S$ contains a triangle. 
We claim that $t\le 3$. Otherwise,  the maximum degree of $G_8$
excludes $T$, while its girth excludes $S$, a contradiction for large
$\ell$. Thus, $t=2$ or $t=3$, giving
$S$ as an induced subgraph of $ Z_1$ and $T$ as an induced subgraph of $ K_{1,3}\cup K_1$, as in \Cref{thm:case3}. 

It remains to consider the case where $S$ is not a star and $T$ is
not a star together with an isolated vertex.
We find that every graph of type $G_4$ is $2K_2$-free, and any disconnected induced subgraph has at most one component containing an edge.
Thus a disconnected induced subgraph in $G_4$ containing an
edge has exactly one isolated vertex $v$, either $c$ or $z$. Indeed, selecting at least two vertices in each part gives a connected induced subgraph even if $cz$ is missing. If
$v=z$, then
remaining vertices lie in the star with center $c$. If  $v=c$, then
they lie in the star with center $z$ and leaves $a,b$. Hence every
such subgraph is a star together with one isolated vertex.
It follows that every graph of type $G_4$ is $T$-free, so $S$ is an induced graph in both $G_1$
and $G_4$. Since all graphs of type $G_4$ are $K_3$-free, $S$ cannot be either of the last two forms from $G_1$. By the assumption that $S$ is not a star, we have
$S=K_{2,t}$ for some $t\ge2$.

Since all graphs of types $G_2$, $G_6$ and $G_{11}$ are  $K_{2,2}$-free and thus $S$-free, they must contain $T$ as an induced subgraph. 
Since all graphs of type $G_{11}$ are $3K_1$-free, $\omega(T)\le \alpha(T)\le 2$, we only need to consider $\omega(T)= 2$ by $T$ is disconnected. Assume that $T$ has two components $H_1, H_2$,
we claim that both $H_1$ and $H_2$ are cliques of order at most two. Indeed, $\alpha(T)\le2$ implies that both components are cliques. 
Since every $K_3$ in $G_2$ contains one of ${a\ \text{and}\ b}$, which ensures this triangle is adjacent to all vertices in $G_2$, a contradiction. 
Thus, $H_1$, $H_2$ are $K_1$ or $K_2$. 
In each graph of type $G_2$, the maximal induced subgraph with two components, one of which contains an edge, is $2K_2$. 
Thus $\{S,T\}=\{K_{2,t},2K_2\}$, as in \Cref{thm:case4}.

\medskip\noindent
\textit{Case 3:
Either $S$ or $T$ is independent. }

Without loss of generality, we assume that $S=rK_1$ with  $r\ge 3$.
Since $\alpha(G_5)=\alpha(G_6)=\alpha(G_{11})=2$,  every graph of type $G_5$, $G_6$ and $G_{11}$ is $S$-free, then $T$ is an induced subgraph
in every sufficiently large $G_5$, $G_6$ and $G_{11}$.
Then $\omega(T)\le \alpha(T)\le 2$. 
Since $T$ is an induced subgraph of $G_5$, $T$ consists of two cliques, one of order at most three, joined by a matching. Note that one clique or the matching may be empty.
As $T$ is also an induced subgraph of a graph of type $G_6$, $T$ is $C_4$-free.
The endvertices of any two matching edges would induce a $C_4$, so
the matching contains at most one edge.
Thus $T$ is either a complete graph, two disjoint complete graphs, or two complete graphs joined by one edge. 
Since every graph of type $G_{11}$ must also contain $T$ as an induced subgraph, $T$ is $P_4$-free. 
Two disjoint cliques of order at least two joined by one edge contain an induced $P_4$, 
so one clique is a singleton, whose vertex is pendant in $T$
when $T$ is an induced subgraph of two complete graphs joined by one edge. 

Therefore, if $T$ is connected, then it is a clique or a clique with one pendant vertex. In either case $T$ is an induced subgraph of $L_b$ for some $b\ge3$. Thus \Cref{thm:case7} holds. 
If $T$ is disconnected, then $T=K_c\cup K_a$, where $1\le c\le a$ and $c\le3$. 
If $r=3$, then $T$ is an induced subgraph of $K_3\cup K_{\max\{3,a\}}$, giving \Cref{thm:case5}. 
Suppose that $r\ge4$. 
All graphs of types $G_7$ and $G_{12}$ are $4K_1$-free, so they contain $T$ as an induced subgraph. In $G_7$ every triangle lies in the clique $K_n$, and $G_{12}$ is also $2K_3$-free. Thus $c\le2$. Since $T$ has at least three vertices, $a\ge2$, so $T$ is an induced subgraph of $K_2\cup K_a$. This gives the conclusion  \Cref{thm:case6}.

\medskip\noindent
\textit{Case 4: Both $S$ and $T$ are disconnected and not independent sets.}

We recall that neither $S$ nor $T$ is induced in $K_2\cup K_1$. It is evident that every disconnected induced subgraph of type $G_1$ is independent
or induced in $K_2\cup K_1$. Thus all graphs of type $G_1$ are both $S$-free and
$T$-free, a contradiction.
This has completed the proof of the necessity part of \Cref{thm:main}.
\qed

\section*{Data availability} 
No data was used for the research described in the article. 

\section*{Declaration of AI usage}
During the development and preparation of this manuscript, the authors used ChatGPT on a limited basis to explore possible approaches to selected parts of the mathematical arguments (namely, exploring a type of counterexample graphs \(G_6\) and locating Seinsche’s theorem \cite{Seinsche1974}), and to improve the language and presentation of the paper. All AI-assisted arguments were carefully checked, revised, and independently verified by the authors. Except for these limited uses, all ideas and proofs in the paper and their presentation were carried out by the authors, who take full responsibility for the correctness and final content of the manuscript.

\section*{Acknowledgement}
Jiaao Li and Hongli Liao are partially supported by National Key Research and Development Program of China (No. 2022YFA1006400), National Natural Science Foundation of China (No. 12571371), Natural Science Foundation of Tianjin (No. 24JCJQJC00130), and the Fundamental Research Funds for the Central Universities, Nankai University (No. 63263076).

\end{document}